\documentclass[11pt]{article}
\usepackage[T1]{fontenc}
\usepackage{lmodern}
\usepackage[margin=27mm]{geometry}
\usepackage{amsmath,amssymb,amsthm,mathtools}
\usepackage{microtype}
\usepackage{xcolor}
\usepackage{tocloft}
\usepackage{newtxtext}
\usepackage{newtxmath}
\usepackage[colorlinks=true,linkcolor=blue,citecolor=blue,urlcolor=blue]{hyperref}

\numberwithin{equation}{section}

\newtheorem{theorem}{Theorem}[section]
\newtheorem{lemma}[theorem]{Lemma}
\newtheorem{proposition}[theorem]{Proposition}

\theoremstyle{remark}
\newtheorem{remark}[theorem]{Remark}

\newcommand{\R}{\mathbb R}

\newcommand{\dd}{\,\mathrm d}
\newcommand{\ii}{\mathrm i}
\DeclareMathOperator{\im}{Im}
\DeclareMathOperator{\re}{Re}
\DeclareMathOperator{\supp}{supp}

\newcommand{\norm}[2]{\|#1\|_{#2}}

\title{Global well-posedness and scattering for defocusing nonlinear
	Schr\"odinger equations on $\mathbb{R}^2$ at almost critical regularity}
\author{Jiajun Wang}
\date{}
\begin{document}
\maketitle
\begin{abstract}
	For every integer $\kappa\ge2$, we prove global well-posedness
	and scattering for the defocusing nonlinear Schr\"odinger equation
	with nonlinearity $|u|^{2\kappa}u$ on $\R^2$, for every initial
	datum in $H^s(\R^2)$ with $s>1-1/\kappa$. The proof follows the framework and ideas of the author's
	earlier work \cite{Wang} on the mass-critical equation, combining
	a modified energy argument with bilinear virial estimates and
	spacetime control of the high-frequency part of the solution.
	To treat the higher powers, we use the low-frequency energy
	density in place of the mass density when estimating interactions
	with very low frequencies.
\end{abstract}

\vspace{10pt}
\section{Introduction}

Let $\kappa\ge2$ be an integer. We consider the 2D defocusing
nonlinear Schr\"odinger equation
\begin{equation}\label{eq:nls}
	\left\{
	\begin{array}{ll}
		\ii\partial_tu+\Delta u=|u|^{2\kappa}u,
		& (t,x)\in\R\times\R^2,\\[2mm]
		u(0,x)=u_0(x),
		& x\in\R^2.
	\end{array}
	\right.
\end{equation}
For sufficiently regular, decaying solutions, the conserved mass
and energy are
\begin{equation*}
	M(u)=\|u\|_{L^2(\R^2)}^2,\qquad
	E(u)=\frac12\|\nabla u\|_{L^2(\R^2)}^2
	+\frac1{2\kappa+2}\|u\|_{L^{2\kappa+2}(\R^2)}^{2\kappa+2}.
\end{equation*}
Equation~\eqref{eq:nls} is invariant under the scaling
\begin{equation*}
	u_\lambda(t,x)=\lambda^{-1/\kappa}u(t/\lambda^2,x/\lambda),
	\qquad \lambda>0,
\end{equation*}
under which
\begin{equation*}
	\|u_\lambda(0)\|_{\dot H^s(\R^2)}
	=\lambda^{1-1/\kappa-s}\|u_0\|_{\dot H^s(\R^2)}.
\end{equation*}
Thus the critical Sobolev regularity is $s_c:=1-1/\kappa$.
The local theory provides solutions in
$H^s(\R^2)$ for $s\ge s_c$, whereas conservation of mass and energy
gives global well-posedness in $H^1(\R^2)$. Below the energy
space, these conservation laws do not directly control the
$H^s(\R^2)$ norm, and additional spacetime estimates are needed
to continue the solution globally.

Scattering in the energy space in dimensions one and two was
established by Nakanishi \cite{Nakanishi1999}. In particular,
his result gives scattering for arbitrary $H^1(\R^2)$ initial
data for \eqref{eq:nls}. Colliander, Grillakis, and Tzirakis
\cite{CGT} subsequently proved a planar correlation estimate
and used it to give another proof of energy-space scattering.
Combining this estimate with the $I$-method, they also established
global well-posedness and scattering for general
$H^s(\R^2)$ initial data in the range
\begin{equation*}
	s>1-\frac1{4\kappa-3}.
\end{equation*}
Their result requires neither radial symmetry nor smallness of
the initial datum. Miao and Zheng \cite{MiaoZheng2015} further
developed the combination of the $I$-method and interaction
Morawetz estimates to treat noninteger powers and sums of powers,
under suitable restrictions on the exponents and the Sobolev
regularity.

For radial initial data, Dodson
\cite[Theorem~1.4]{Dodson2019} proved global well-posedness and
scattering throughout the range
\begin{equation*}
	s>1-\frac1\kappa=s_c.
\end{equation*}
His proof combines the $I$-method with long-time Strichartz
estimates. Our main result is the following.

\begin{theorem}[Global well-posedness and scattering]\label{main}
	For every $s>s_c$ and $u_0\in H^s(\R^2)$, \eqref{eq:nls} has a unique global solution in the local Strichartz class. For every admissible pair $(q,r)$ in \eqref{eq:admissible},
	\begin{equation*}
		u\in C(\R;H^s(\R^2))\cap L^q_{\rm loc}(\R;W^{s,r}(\R^2)).
	\end{equation*}
	The solution depends continuously on the initial datum in both norms on every compact time interval. Moreover, there exist unique $u_\pm\in H^s(\R^2)$ such that
	\begin{equation*}
		\lim_{t\to\pm\infty}\|u(t)-e^{\ii t\Delta}u_\pm\|_{H^s(\R^2)}=0.
	\end{equation*}
\end{theorem}

Theorem~\ref{main} removes the radial assumption from the
two-dimensional result of \cite{Dodson2019} and improves the
regularity range in \cite{CGT} for the polynomial nonlinearities
considered here. For example, when $\kappa=2$, the threshold in
\cite{CGT} is $s>4/5$, while Theorem~\ref{main} applies to every
$s>1/2$. The endpoint $s=s_c$ is not included in our result.

The proof develops the bootstrap framework introduced in the
author's earlier work \cite{Wang} for the mass-critical equation.
We control a modified energy together with spacetime norms of
the high-frequency part and products between low and high
frequencies. Frequency-localized bilinear virial estimates
provide the product bounds needed to estimate the variation
of the modified energy and improve the bootstrap assumptions.

For $\kappa\ge2$, the mass grows under the rescaling used to
normalize the modified energy. Consequently, a bound involving
the low-frequency mass need not remain uniform under this
rescaling. We address this issue by pairing the low-frequency
energy density with the high-frequency momentum in the bilinear
virial argument.  After establishing global
well-posedness, we prove scattering using the planar correlation
estimate of \cite{CGT} and the high-frequency bounds obtained
from the bootstrap.

\begin{remark}
	Recently, Su and Zhao \cite{SZ} proved global well-posedness
	and scattering for the three-dimensional defocusing cubic
	Schr\"odinger equation with general initial data in
	$H^s(\R^3)$ for every $s>1/2$. They also suggest that their
	framework, based on directional interaction estimates and
	induction on frequency, may apply to the problem considered
	here.
	Our use of the low-frequency energy density to treat very
	low frequencies is partially inspired by their ideas.
\end{remark}

\vspace{10pt}
\noindent
\textbf{Road map of the proof.}
The main text follows the framework of \cite{Wang}. The additional
estimates are collected in Lemma~\ref{inputs}, which controls
\begin{equation*}
	\|u_H\|_{L^4(J\times\R^2)},\qquad
	Y_{\kappa,L}(u_H;J),\qquad
	Y_{\kappa,L}(S(t)f;J),
\end{equation*}
and the frequency sum in \eqref{main-many}.
Here $Y_{\kappa,L}$ measures the $L^2$ product of a wave with
$\kappa$ translated low-frequency factors, as defined in \eqref{Y}.

Appendix~\ref{virials} first establishes estimates with 
errors. Lemma~\ref{mass-pair}, obtained from a bilinear virial
identity, controls the $L^4$ norm of a wave and products at
separated frequencies. For very low frequencies,
Lemma~\ref{radial} pairs the low-frequency energy density with
the high-frequency momentum; \eqref{recoverann} and
\eqref{recovergrp} convert this bound into the required products.
The errors remaining in these estimates are
\begin{equation*}
	\sup_d\|u_H(t,x+d)(P_H-P_{H/2})F(u)(t,x)\|_{L^1(J\times\R^2)}
	\quad\text{and}\quad
	\|P_{c_\kappa A}\sigma_A\|_{L^1(J\times\R^2)}.
\end{equation*}

Appendix~\ref{integrated} closes these estimates through a
bootstrap on the frequency sum.
The reductions \eqref{annular-forcing-error} and
\eqref{low-energy-forcing-error} bound the two errors above by
$\sum_{N_1\ge cH}\mathcal I(N_1)$ and
$A^2\log^{2\kappa}(2+A)\sum_{N_1\ge cA}\mathcal I(N_1)$,
respectively. Assuming the bound \eqref{sum-small} for the weighted frequency sum,
we obtain \eqref{weighted-error-tail}:
\begin{equation*}
	\sum_{N_1\ge cR}\mathcal I(N_1)
	\lesssim
	\frac{N^{-\delta/3}}{\omega_N(R)\Lambda_N(R)^2}.
\end{equation*}
Thus both errors in Appendix~\ref{virials} are controlled by
the bootstrap assumption.

We then use those estimates to improve the same assumption.
Each $\mathcal I(N_1)$ reduces to products
$\sup_d\int_J\int_{\R^2}|u_H(t,x+d)|^2|u_D(t,x)|^{2\kappa}
\dd x\dd t$, with $H\sim_\kappa N_1$.
For very low, separated, and comparable frequencies, these
are bounded by \eqref{radialbound}--\eqref{recovergrp},
\eqref{mass-pair-bound}, and \eqref{fourth}, respectively.
These bounds improves \eqref{sum-small}, successfully
closing the bootstrap in Lemma~\ref{error-sum} and proving \eqref{main-many}.

Finally, the now established error bounds can be substituted
into Appendix~\ref{virials} without any bootstrap assumption
on the frequency sum. This 
gives \eqref{main-ann} and \eqref{free-test}.

\vspace{10pt}
\noindent
\textbf{Organization of the proofs.}
Section~\ref{sec:tools} collects the analytic estimates and
establishes the local theory. Section~3 introduces the modified
energy and the bootstrap assumptions, estimates the variation
of the modified energy, and derives the Duhamel estimates from
Lemma~\ref{inputs}. Section~4 improves the bootstrap bounds and
proves global well-posedness and scattering in
Theorem~\ref{main}. Appendix~\ref{virials} establishes the
bilinear virial estimates, including the estimates involving
the low-frequency energy density. Appendix~\ref{integrated}
uses these estimates to control the frequency sum
and complete the proof of Lemma~\ref{inputs}.

\vspace{10pt}
\noindent
\textbf{Notation.}
\begin{itemize}
	\item By $u\in C([0,T];B)$ (or $L^p([0,T];B)$) for a
	Banach space $B$, we mean that $u$ is a continuous
	(or Bochner $L^p$) map from $[0,T]$ to $B$;
	see \cite[page 301]{evans2022partial}.
	
	\item By $A\lesssim B$ (resp. $A\sim B$), we mean that
	there exists a positive constant $C$ such that $A\le CB$
	(resp. $C^{-1}B\le A\le CB$).
	If the constant $C$ depends on $p$, then we write
	$A\lesssim_p B$ (resp. $A\sim_p B$).

	\item By $\norm f{L^p}$ and $\langle f,g\rangle$, we mean
	$\norm f{L^p(\R^2)}$ and
	$\int_{\R^2}f(x)\overline{g(x)}\dd x$, respectively.
	Unless otherwise indicated, all spatial norms are taken on $\R^2$.
	
	\item By $|x|$ and $\langle x\rangle$, we mean the Euclidean norm
	of $x$ and $(1+|x|^2)^{1/2}$, respectively. 
	
	\item By $\widehat f$, we mean the spatial Fourier
	transform of $f$.

\end{itemize}
\vspace{10pt}
\noindent
\textbf{Disclosure of AI assistance.}
The author used ChatGPT-6.2 Astra during the preparation and
revision of this paper to assist with developing several
arguments (especially those concerning scattering and the appendix estimates), checking calculations, and revising the exposition
and \LaTeX{} code.
The author takes full responsibility for the mathematical
claims, proofs, and references presented in the paper.

\section{Analytic tools and local solutions}\label{sec:tools}

Fix a radial smooth function $\chi$, with $0\le\chi\le1$, equal to one on $|\xi|\le1$ and zero on $|\xi|\ge2$. Set
\begin{equation*}
 P_L:=\chi(D/L),\qquad Q_L:=1-P_L.
\end{equation*}
\begin{equation*}
 u_1:=P_1u,\qquad u_L:=(P_L-P_{L/2})u, \quad \forall L\ge 2.
\end{equation*}
Thus $u=\sum_Lu_L$, and $\supp\widehat u_L\subset\{L/2\le|\xi|\le2L\}$ for $L\ge2$. The cutoffs $P_L,Q_L$ also make sense for non-dyadic $L$.

The following two-dimensional Strichartz estimates follow from
Keel--Tao~\cite[Theorem 1.2]{KT}.

\begin{proposition}[Corresponding to Proposition 2.1 in \cite{Wang}]\label{prop:strichartz}
	We call a pair $(q,r)$ Schr\"odinger admissible if
	\begin{equation}\label{eq:admissible}
		\frac{2}{q}+\frac{2}{r}=1,\qquad
		2\le q,r\le\infty,\qquad (q,r)\ne(2,\infty).
	\end{equation}
	Let $S(t):=e^{\ii t\Delta}$.
	For every admissible pair $(q,r)$, the homogeneous
	Strichartz estimate gives
	\begin{equation*}
		\norm{S(t)f}{L^q(\R;L^r(\R^2))}
		\lesssim_{q,r}\norm{f}{L^2(\R^2)}.
	\end{equation*}
	If $(\widetilde q,\widetilde r)$ is another
	admissible pair, $J\subset\R$ is an interval,
	and $a\in J\cap\R$, then the inhomogeneous
	Strichartz estimate gives
	\begin{equation}\label{eq:inhomogeneous}
		\left\|\int_a^t S(t-\tau)G(\tau)\dd\tau
		\right\|_{L^q(J;L^r(\R^2))}
		\lesssim_{q,r,\widetilde q,\widetilde r}
		\norm{G}{L^{\widetilde q'}(J;L^{\widetilde r'}(\R^2))}.
	\end{equation}
	In particular, the right side $\norm G{L^{4/3}(J\times \R^2)}$ controls the output in $L^4(J\times\R^2)$ and $L^\infty(J;L^2(\R^2))$.
\end{proposition}

Applying the estimate from
Christ--Kiselev~\cite[Theorem 1.2]{CK}, we can transfer estimates
for the free evolution to the corresponding
retarded and advanced Duhamel integrals.
\begin{lemma}[Corresponding to Lemma 2.3 in \cite{Wang}]\label{lem:transfer}
	Let $J\subset\R$ be an interval, let $Y$ be a Banach
	space, and let $M(D)$ be an $L^2(\R^2)$-bounded
	Fourier multiplier.
	Suppose that $\mathcal A(t)$ is a measurable family
	of linear maps for which the expressions below
	are well-defined, and assume that
	\begin{equation*}
		\norm{\mathcal A(t)S(t)M(D)f}{L^r(J;Y)}
		\le A\norm{f}{L^2(\R^2)}.
	\end{equation*}
	If $p'<r\le\infty$ and $(p,q)$ is admissible, then
	\begin{equation*}
		\left\|
		\mathcal A(t)
		\int_{J\cap(-\infty,t)}
		S(t-\tau)M(D)G(\tau)\dd\tau
		\right\|_{L^r(J;Y)}
		\lesssim_{p,q,r}
		A\norm{G}{L^{p'}(J;L^{q'}(\R^2))}.
	\end{equation*}
	The same estimate holds with $J\cap(-\infty,t)$
	replaced by $J\cap(t,\infty)$.
	In particular, taking $(p,q)=(4,4)$ gives
	\begin{equation*}
		\left\|
		\mathcal A(t)
		\int_{J\cap(-\infty,t)}
		S(t-\tau)M(D)G(\tau)\dd\tau
		\right\|_{L^r(J;Y)}
		\lesssim_r
		A\norm{G}{L^{4/3}(J\times\R^2)},
		\qquad r>4/3.
	\end{equation*}
\end{lemma}

\begin{proof}
	The proof is identical to the one in \cite[Lemma 2.3]{Wang}.
	
\end{proof}

We also use Bernstein, Sobolev embedding, and the two-dimensional
Gagliardo--Nirenberg inequality in the following forms.
\begin{equation*}
	\supp\widehat v\subset\{|\xi|\le A\}\quad\Longrightarrow\quad
	\|v\|_{L^q(\R^2)}\lesssim_{p,q} A^{2/p-2/q}\|v\|_{L^p(\R^2)},\qquad 1\le p\le q\le\infty .
\end{equation*}
\begin{equation}\label{gn}
	\|v\|_{L^{2\kappa}(\R^2)}\lesssim_\kappa\|v\|_{\dot H^{s_c}(\R^2)},\qquad
	\|v\|_{L^{4\kappa}(\R^2)}^\kappa\lesssim_\kappa\|\nabla v\|_{L^2(\R^2)}^{\kappa-1}\|v\|_{L^4(\R^2)} .
\end{equation}

The Strichartz estimates yield the following local well-posedness
result for \eqref{eq:nls}.
\begin{lemma}[Corresponding to Lemma 2.4 in \cite{Wang}]\label{local}
	For every $s>s_c$ and $R>0$ there is a $T=T(s,\kappa,R)>0$ such that each $f$ with $\|f\|_{H^s(\R^2)}\le R$ gives a unique solution on $[a-T,a+T]$ in the local Strichartz class, with $u(a)=f$. The solution depends continuously on the datum in the norms of Theorem~\ref{main} on this interval.
\end{lemma}

\vspace{10pt}
\section{The modified energy and a mass--momentum identity}
It suffices here to consider $s_c<s<1$. Fix $0<\varepsilon<1/4$ and put $a:=[1000(4\kappa+2)^2]^{-1}$.
For $N$ sufficiently large and dyadic set $L:=N^{1-\varepsilon}$ and $J:=[0,t_1]$. We first work with Schwartz solutions on $|J|\le N^p$, for fixed $p>0$. Define the modified energy
\begin{equation}\label{energy}
	\mathcal E_N(u):=\tfrac12\|\nabla P_Nu\|_{L^2(\R^2)}^2+
	\tfrac1{2\kappa+2}\|P_Nu\|_{L^{2\kappa+2}(\R^2)}^{2\kappa+2}
	+\tfrac12 N^{2(1-s)}\||D|^s Q_Nu\|_{L^2(\R^2)}^2 .
\end{equation}

\vspace{7pt}
\subsection{Framework of the energy bootstrapping}
We first estimate the variation in $\mathcal E_N(u)$ on $J$. The equation for $P_Nu$ has right-hand side $F(P_Nu)+R$, where $R:=P_NF(u)-F(P_Nu)$.
Differentiating \eqref{energy} gives $\frac{d}{dt}\mathcal E_N(u)=J_1+J_2+J_3$, where
\begin{equation}\label{energy-kin}
	J_1(t):=\im\int_{\R^2}\overline{-\Delta P_Nu}\,R\dd x ,
\end{equation}
\begin{equation}\label{energy-pot}
	J_2(t):=\im\int_{\R^2}\overline{F(P_Nu)}\,R\dd x ,
\end{equation}
\begin{equation}\label{energy-tail}
	J_3(t):=N^{2(1-s)}\im\int_{\R^2}\overline{|D|^{2s}Q_N^2u}\,F(u)\dd x .
\end{equation}
We also set
\begin{equation}\label{Y}
	Y_{\kappa,L}(h;J):=\sup_{d\in\R^2}
	\|(P_Lu(t,x+d))^\kappa h(t,x)\|_{L^2(J\times\R^2)} .
\end{equation}
Then one can consider the following bootstrap assumptions:
\begin{equation}\label{boot3}
	\sup_{t\in J}\mathcal E_N(u(t))\le1,\qquad
	\|Q_Lu\|_{L^{4\kappa}(J\times\R^2)}\le L^{-1/(2\kappa)},\qquad
	Y_{\kappa,L}(Q_{aN}u;J)\le N^{-5/4}.
\end{equation}

\begin{lemma}[Corresponding to Lemma 3.2 in \cite{Wang}]\label{variation-lem}
	Assume \eqref{boot3} and put
	\begin{equation*}
		D_{2\kappa+2}:=Y_{\kappa,L}(Q_{aN}u;J)^2+
		\frac{\log^2(2+N)}{N^2}\|Q_Lu\|_{L^{4\kappa}(J\times\R^2)}^{2\kappa}
		+\frac{\log^{2\kappa+4}(2+N)}{N^3}.
	\end{equation*}
	Then
	\begin{equation}\label{variation}
		\int_J|\partial_t\mathcal E_N(u(t))|\dd t\lesssim N^2 D_{2\kappa+2}\lesssim N^{-\varepsilon/2}.
	\end{equation}
	If $q\in L^\infty(J\times\R^2)$ has spatial Fourier support in $|\xi|\le L$, then
	\begin{equation}\label{qs1}
		\int_J\left|\int_{\R^2}q\,\overline{P_Nu}\,R\dd x\right|\dd t
		\lesssim \|q\|_{L^\infty(J\times\R^2)} D_{2\kappa+2}.
	\end{equation}
	The constants may depend on $s,\kappa,p,\varepsilon,a$ and the cutoffs.
\end{lemma}
\begin{proof}
	Decompose each input as
	\begin{equation}\label{decomp}
		u=P_Lu+P_{2aN}Q_Lu+Q_{2aN}u.
	\end{equation}
	For $a$ sufficiently small and $N$ sufficiently large, every nonzero
	term in the expansions of \eqref{energy-kin}--\eqref{energy-tail}
	and \eqref{qs1} contains at least two factors from
	$Q_{2aN}u$. We use this restriction before taking absolute values.
	
	We next bound the product of $(P_Lu)^\kappa$ and $Q_{2aN}u$ by
	$Y_{\kappa,L}(Q_{aN}u;J)$. By definition,
	\begin{equation*}
		Q_{2aN}u=Q_{aN}u-P_{2aN}Q_{aN}u.
	\end{equation*}
	To estimate both terms, observe that for every $y,z\in\R^2$,
	translation in $x$ and \eqref{Y} give
	\begin{equation}\label{shift}
		\big\|(P_Lu(t,x+y))^\kappa
		(Q_{aN}u)(t,x+z)\big\|_{L^2(J\times\R^2)}
		\le Y_{\kappa,L}(Q_{aN}u;J).
	\end{equation}
	Let $k_{2aN}$ be the convolution kernel of $P_{2aN}$.
	By Minkowski's inequality and \eqref{shift} with $z$ replaced
	by $z-\eta$,
	\begin{equation*}
		\big\|(P_Lu(t,x+y))^\kappa
		(P_{2aN}Q_{aN}u)(t,x+z)\big\|_{L^2(J\times\R^2)}
		\le
		\int_{\R^2}|k_{2aN}(\eta)|\,
		Y_{\kappa,L}(Q_{aN}u;J)\,\dd\eta.
	\end{equation*}
	Since
	$\|k_{2aN}\|_{L^\infty(J;L^1(\R^2))}
	=\|k_1\|_{L^\infty(J;L^1(\R^2))}$,
	the triangle inequality now yields
	\begin{equation}\label{tran}
		\sup_{y,z\in\R^2}
		\big\|(P_Lu(t,x+y))^\kappa
		(Q_{2aN}u)(t,x+z)\big\|_{L^2(J\times\R^2)}
		\lesssim Y_{\kappa,L}(Q_{aN}u;J).
	\end{equation}
	
	We shall also use the $L^4(J\times\R^2)$ estimate for the two
	high-frequency factors. The annular estimate \eqref{main-ann}
	of Lemma~\ref{inputs}, proved in Appendix~\ref{integrated}, gives
	\begin{equation}\label{ttt}
		\|Q_{2aN}u\|_{L^4(J\times\R^2)}
		\lesssim_a
		\frac{\log(2+N)}{N}
		+\frac{1}{N}\sum_{j\ge1}2^{-js}\log(2+2^jN)
		\lesssim_{a,s}\frac{\log(2+N)}{N}.
	\end{equation}
	Here we summed first over $aN\le H\le N$ and then over
	$H=2^jN>N$.
	
	We now apply these estimates to \eqref{qs1}.
	Expand the $2\kappa+2$ inputs using \eqref{decomp} and discard
	the terms that vanish by the frequency restriction above. For fixed spatial translations
	$y_1,\ldots,y_{2\kappa+2}$, denote the translated factors by
	$b_1,\ldots,b_{2\kappa+2}$, in any order and up to complex
	conjugation. At least two come from $Q_{2aN}u$, so we may take
	$b_i(t,x)=(Q_{2aN}u)(t,x+y_i)$, $i=1,2$.
	For the remaining $2\kappa$ factors, the arithmetic--geometric
	mean inequality gives
	\begin{equation*}
		\prod_{i=3}^{2\kappa+2}|b_i|
		\le \frac{1}{2\kappa}\sum_{i=3}^{2\kappa+2}|b_i|^{2\kappa}.
	\end{equation*}
	If $b_i$ comes from $P_Lu$, pair $\kappa$ copies with $b_1$
	and the remaining $\kappa$ copies with $b_2$.
	The estimate \eqref{tran} gives
	\begin{equation*}
		\big\|b_1b_2|b_i|^{2\kappa}\big\|_{L^1(J\times\R^2)}
		\le
		\|b_1b_i^\kappa\|_{L^2(J\times\R^2)}
		\|b_2b_i^\kappa\|_{L^2(J\times\R^2)}
		\lesssim Y_{\kappa,L}(Q_{aN}u;J)^2.
	\end{equation*}
	If $b_i$ comes from either $P_{2aN}Q_Lu$ or $Q_{2aN}u$,
	then $Q_{2aN}u=Q_{2aN}Q_Lu$ and
	\begin{equation*}
		\|b_i\|_{L^{4\kappa}(J\times\R^2)}
		\lesssim \|Q_Lu\|_{L^{4\kappa}(J\times\R^2)}.
	\end{equation*}
	By H\"older's inequality and \eqref{ttt},
	\begin{equation*}
		\big\|b_1b_2|b_i|^{2\kappa}\big\|_{L^1(J\times\R^2)}
		\le
		\|b_1\|_{L^4(J\times\R^2)}
		\|b_2\|_{L^4(J\times\R^2)}
		\|b_i\|_{L^{4\kappa}(J\times\R^2)}^{2\kappa}
		\lesssim
		\frac{\log^2(2+N)}{N^2}
		\|Q_Lu\|_{L^{4\kappa}(J\times\R^2)}^{2\kappa}.
	\end{equation*}
	All the bounds above are uniform in $y_1,\ldots,y_{2\kappa+2}$.
	Integrating against the projection kernels and summing gives
	\eqref{qs1}.
	
	For \eqref{energy-kin}, the kernel of $-N^{-2}\Delta P_N$ has
	uniformly bounded $L^1$ norm. Following the same argument as in
	\eqref{qs1}, we obtain
	\begin{equation*}
		\int_J |J_1(t)|\,\dd t\lesssim N^2D_{2\kappa+2}.
	\end{equation*}
	For \eqref{energy-pot}, apply \eqref{decomp} to all $4\kappa+2$
	inputs. In every nonzero summand at least one of the $2\kappa+1$
	inputs to $R$ comes from $Q_{2aN}u$. Choose one such factor
	inside $R$. By the frequency restriction proved above, we can
	choose a second $Q_{2aN}u$ factor among the other $4\kappa+1$
	inputs. At most one of the two chosen factors belongs to $F(P_Nu)$.
	We may therefore set aside $2\kappa$ other factors from $F(P_Nu)$
	and estimate them in $L^\infty(J\times\R^2)$, leaving both chosen
	high-frequency factors in the product of the remaining $2\kappa+2$ inputs.
	
	Each of these $2\kappa$ factors has the form $P_Nb$ or its conjugate,
	where $b$ is one of the three summands in \eqref{decomp}.
	The potential term in \eqref{energy} and Bernstein's inequality
	bound $\|P_1P_Nu\|_{L^\infty(J\times\R^2)}$ by a constant.
	For $2\le H\le4N$, we also have 
	\begin{equation*}
		\|(P_H-P_{H/2})P_Nu\|_{L^\infty(J\times\R^2)}
		\lesssim
		H\|(P_H-P_{H/2})P_Nu\|_{L^\infty(J;L^2(\R^2))}
		\lesssim
		\|\nabla P_Nu\|_{L^\infty(J;L^2(\R^2))}
		\lesssim 1.
	\end{equation*}
	Summing over $H$ and applying the projection defining $b$ gives
	$\|P_Nb\|_{L^\infty(J\times\R^2)}\lesssim\log(2+N)$.
	Applying this bound to the $2\kappa$ factors set aside above and
	the preceding product bound to the remaining $2\kappa+2$ factors gives
	\begin{equation*}
		\int_J |J_2(t)|\,\dd t
		\lesssim \log^{2\kappa}(2+N)D_{2\kappa+2}
		\lesssim_\kappa N^2D_{2\kappa+2}.
	\end{equation*}
	
	For \eqref{energy-tail}, the $2\kappa+2$ factors already include
	two from $Q_{2aN}u$. Put $C_\kappa:=32(4\kappa+2)$ and split
	the differentiated input $|D|^{2s}Q_N^2u$ as 
	\begin{equation*}
		|D|^{2s}Q_N^2u= |D|^{2s}Q_N^2P_{C_kN}u+|D|^{2s}Q_N^2Q_{C_kN}u.
	\end{equation*}
	The kernel of $N^{-2}N^{2(1-s)}|D|^{2s}Q_N^2P_{C_\kappa N}$
	has uniformly bounded $L^1$ norm. Indeed, after rescaling
	$\xi=N\eta$ its symbol is a fixed smooth function supported in
	$1\le|\eta|\le2C_\kappa$. The first term therefore costs at most
	$CN^2D_{2\kappa+2}$ as in \eqref{energy-kin}.
	
	For the second term, expand all $2\kappa+2$ inputs into dyadic
	annuli and let $N_1\ge\cdots\ge N_{2\kappa+2}$ be their radii.
	The factor $Q_{C_\kappa N}u$ gives $N_1>C_\kappa N/2$, and
	integration in $x$ gives $N_2\ge N_1/[100(4\kappa+2)]$.
	
	Suppose that the factor $Q_{C_\kappa N}u$ is localized to the annulus
	of radius $N_i$. On this annulus, the multiplier
	$N^{2(1-s)}|D|^{2s}Q_N^2Q_{C_\kappa N}$, localized by a smooth cutoff
	equal to one on the annulus, has a convolution kernel with
	$L^1(\R^2)$ norm at most $C N^{2(1-s)}N_i^{2s}$.
	Indeed, after rescaling $\xi=N_i\eta$ and dividing by
	$N^{2(1-s)}N_i^{2s}$, the symbol is smooth on a fixed annulus
	with uniformly bounded derivatives. Since $N_i\le N_1$ and $N_1>N$,
	this kernel bound is at most
	$C N^{2(1-s)}N_1^{2s}=C\Lambda_N(N_1)^2$.
	
	Thus we can apply \eqref{main-many} of Lemma~\ref{inputs}  and bound the contribution
	from $Q_{C_\kappa N}u$ by
	\begin{equation*}
		C_\kappa\sum_{N_1>8(4\kappa+2)N}
		\Lambda_N(N_1)^2\,\mathcal I(N_1)
		\lesssim \frac{\log^{2\kappa+4}(2+N)}{N}.
	\end{equation*}
	Combining this with the bound for $P_{C_\kappa N}u$ gives
	\begin{equation*}
		\int_J |J_3(t)|\,\dd t
		\lesssim
		N^2D_{2\kappa+2}+\frac{\log^{2\kappa+4}(2+N)}{N}
		\lesssim N^2D_{2\kappa+2}.
	\end{equation*}
	Adding the three estimates and substituting \eqref{boot3},
	we obtain
	\begin{equation*}
		\int_J |\partial_t\mathcal E_N(u(t))|\,\dd t
		\lesssim
		N^{-1/2}+L^{-1}\log^2(2+N)
		+N^{-1}\log^{2\kappa+4}(2+N)
		\lesssim N^{-\varepsilon/2}.
	\end{equation*}
	This proves \eqref{variation}.
	
\end{proof}

Next we give three estimates that do not appear in \cite{Wang}.
The annular bounds \eqref{main-ann} and the frequency sum
\eqref{main-many} are used in the proof of Lemma~\ref{variation-lem}
above. 
The free solution estimate \eqref{free-test} is used below to derive
the Duhamel estimate \eqref{test-transfers}.
Together with the bounds obtained by summing \eqref{main-ann}, these
estimates enter the proofs of Propositions~\ref{high} and~\ref{tail},
which improve the two spacetime bounds in \eqref{boot3}.

For $H\ge1$, put
\begin{equation*}
	\Lambda_N(H):=\min\{H,N^{1-s}H^s\}.
\end{equation*}
Consequently, the first bound
in \eqref{boot3}, Plancherel, and Bernstein give, for dyadic $H\ge2$,
\begin{equation}\label{space}
	\|u_H\|_{L^\infty(J;L^2(\R^2))}
	\lesssim\Lambda_N(H)^{-1},
	\qquad
	\|u_H\|_{L^\infty(J\times\R^2)}
	\lesssim\frac{H}{\Lambda_N(H)},
	\qquad
	\|P_1u\|_{L^\infty(J\times\R^2)}\lesssim1 .
\end{equation}

\begin{lemma}\label{inputs}
	Fix $p>0$ and assume that \eqref{boot3} holds
	on an interval $J$ of length $|J|\le N^p$. For dyadic
	$H\gtrsim L$, we have
	\begin{equation}\label{main-ann}
		\|u_H\|_{L^4(J\times\R^2)}
		\lesssim\frac{\log(2+H)}{\Lambda_N(H)},
		\qquad
		Y_{\kappa,L}(u_H;J)
		\lesssim\frac{\log^2(2+H)}
		{\sqrt H\,\Lambda_N(H)} .
	\end{equation}
	For the same range of $H$, if $f\in L^2(\R^2)$ has Fourier
	support in $\{H/4\le|\xi|\le4H\}$, then
	\begin{equation}\label{free-test}
		Y_{\kappa,L}(S(t)f;J)
		\lesssim\frac{\log^2(2+H)}{\sqrt H}\,
		\|f\|_{L^2(\R^2)} .
	\end{equation}
	
	For each dyadic $N_1\ge2$, define
	\begin{equation}\label{terms}
		\mathcal I(N_1):=
		\sum_{\substack{
				N_1\ge N_2\ge\cdots\ge N_{2\kappa+2}\ge1\\
				N_2\ge N_1/[100(4\kappa+2)]}}
		\ \sup_{d_1,\ldots,d_{2\kappa+2}\in\R^2}
		\int_J\int_{\R^2}
		\prod_{i=1}^{2\kappa+2}
		|u_{N_i}(t,x+d_i)|\dd x\dd t ,
	\end{equation}
	where the sum is over dyadic $N_2,\ldots,N_{2\kappa+2}$. Then
	\begin{equation}\label{main-many}
		\sum_{N_1>8(4\kappa+2)N}
		\Lambda_N(N_1)^2\,\mathcal I(N_1)
		\lesssim\frac{\log^{2\kappa+4}(2+N)}{N}.
	\end{equation}
\end{lemma}

The proof of Lemma~\ref{inputs} is given in
Appendix~\ref{integrated}. It uses the radial estimates of
Appendix~\ref{virials} to establish \eqref{main-many}, and then obtains \eqref{main-ann} and
\eqref{free-test}.
As a direct corollary, for fixed $c>0$, $H\ge cL$ and $N$ sufficiently large, summing \eqref{main-ann} gives
\begin{equation}\label{sum-annuli}
	Y_{\kappa,L}(Q_Hu;J)
	\lesssim_c
	\frac{\log^2(2+H)}{\sqrt H\,\Lambda_N(H)},
	\qquad
	\|Q_Hu\|_{L^4(J\times\R^2)}
	\lesssim_c\frac{\log(2+H)}{\Lambda_N(H)} .
\end{equation}

\vspace{7pt}
\subsection{Duhamel estimates}

We apply Lemma~\ref{lem:transfer} to the free solution estimate
\eqref{free-test}.

Fix $p>0$, assume \eqref{boot3} on an interval
$J$ with $|J|\le N^p$, and let $I=[c,d]\subset J$.
Throughout this subsection, $m(D)$ denotes a spatial Fourier
multiplier with $\|m\|_{L^\infty(\R^2)}\le1$.

Suppose that $H\gtrsim L$ is dyadic and
$\supp m\subset\{H/4\le|\xi|\le4H\}$. Then, for every $y\in\R^2$,
\begin{equation}\label{test-transfers}
	\left\|
	\bigl((P_Lu)(t,x+y)\bigr)^\kappa
	\int_c^t (S(t-r)m(D)G(r))(x)\dd r
	\right\|_{L^2(I\times\R^2)}
	\lesssim
	\frac{\log^2(2+H)}{\sqrt H}
	\|G\|_{L^{4/3}(I\times\R^2)} .
\end{equation}
Indeed, $m(D)f$ has the Fourier support required in \eqref{free-test},
and $\|m(D)f\|_{L^2(\R^2)}\le\|f\|_{L^2(\R^2)}$. Thus
\eqref{free-test} and the definition of $Y_{\kappa,L}$ in \eqref{Y}
give
\begin{equation*}
	\left\|
	\bigl((P_Lu)(t,x+y)\bigr)^\kappa (S(t)m(D)f)(x)
	\right\|_{L^2(I\times\R^2)}
	\lesssim
	\frac{\log^2(2+H)}{\sqrt H}\|f\|_{L^2(\R^2)} .
\end{equation*}
Applying Lemma~\ref{lem:transfer} with the admissible pair $(4,4)$
gives \eqref{test-transfers}. The same estimate holds with
$(P_Lu)(t,x+y)$ replaced by its complex conjugate, since the
left-hand side depends only on its modulus.

For the $L^4$ estimate, the Strichartz estimate gives
\begin{equation*}
	\|S(t)m(D)f\|_{L^4(I\times\R^2)}
	\lesssim\|m(D)f\|_{L^2(\R^2)}
	\le\|f\|_{L^2(\R^2)} .
\end{equation*}
Lemma~\ref{lem:transfer} therefore gives
\begin{equation}\label{eq:duhamel-unweighted}
	\left\|\int_c^t S(t-r)m(D)G(r)\dd r\right\|_{L^4(I\times\R^2)}
	\lesssim\|G\|_{L^{4/3}(I\times\R^2)} .
\end{equation}
This holds for every $m$ with $\|m\|_{L^\infty(\R^2)}\le1$. The advanced estimate in
Lemma~\ref{lem:transfer} gives
\eqref{test-transfers} and \eqref{eq:duhamel-unweighted} with
$\int_t^d$ in place of $\int_c^t$.

\vspace{10pt}
\section{Global well-posedness above the critical regularity}

\vspace{7pt}
\subsection{\texorpdfstring{Improving the bound for
		$Y_{\kappa,L}(Q_{aN}u)$}{Improving the high--low bound}}

\begin{proposition}[Corresponding to Proposition 4.3 in \cite{Wang}]
	\label{high}
	Assume \eqref{boot3} and $|J|\le N^p$. Then
	\begin{equation}\label{y-improved}
		Y_{\kappa,L}(Q_{aN}u;J)
		\lesssim N^{-3/2}\log^2(2+N).
	\end{equation}
\end{proposition}

\begin{proof}
	Apply the first estimate in \eqref{sum-annuli} with $H=aN$, using
	$aN\ge L$ for sufficiently large $N$ and $\Lambda_N(aN)=aN$.
	
\end{proof}

We next estimate $Q_Nu$ in $L^4(J\times\R^2)$ and
$L^{4\kappa}(J\times\R^2)$.

\begin{lemma}[Corresponding to Lemma 4.4 in \cite{Wang}]\label{entire-high}
	Assume \eqref{boot3} and $|J|\le N^p$. Then
	\begin{equation}\label{above-N}
		\|Q_Nu\|_{L^4(J\times\R^2)}\lesssim N^{-1},
		\qquad
		\|Q_Nu\|_{L^{4\kappa}(J\times\R^2)}\lesssim N^{-1/\kappa}.
	\end{equation}
\end{lemma}

\begin{proof}
	Since $Q_Nu_H=0$ for $H\le N/2$ and $Q_N$ has uniformly bounded
	operator norm on both $L^4(\R^2)$ and $L^{4\kappa}(\R^2)$, it
	suffices to prove
	\begin{equation}\label{entire-high-annular}
		\|u_H\|_{L^4(J\times\R^2)}
		\lesssim \frac{\log(2+H/N)}{\Lambda_N(H)},
		\qquad \forall H\ge N/2.
	\end{equation}
	Indeed, interpolation with the $L^\infty(J\times\R^2)$ bound in
	\eqref{space} then gives
	\begin{equation*}
		\|u_H\|_{L^{4\kappa}(J\times\R^2)}
		\lesssim
		\frac{H^{1-1/\kappa}\log^{1/\kappa}(2+H/N)}{\Lambda_N(H)}.
	\end{equation*}
	For $H\sim 2^jN$, $j\ge0$, we have $\Lambda_N(H)\sim N2^{js}$.
	Thus the two norms in \eqref{above-N} are
	bounded by
	\begin{equation*}
		\frac{1}{N}\sum_{j\ge0}(1+j)2^{-js},
		\qquad
		\frac{1}{N^{1/\kappa}}
		\sum_{j\ge0}(1+j)^{1/\kappa}2^{-j(s-s_c)},
	\end{equation*}
	respectively, where $s_c=1-1/\kappa$. Both sums converge since
	$s>s_c$.
	
	It remains to prove \eqref{entire-high-annular}. Fix a dyadic
	$H\ge N/2$ and let $t_0$ be the left endpoint of $J$. By Duhamel's
	formula and the Strichartz estimate,
	\begin{equation*}
		\|u_H\|_{L^4(J\times\R^2)}
		\lesssim
		\|u_H(t_0)\|_{L^2(\R^2)}
		+
		\left\|
		\int_{t_0}^t S(t-r)(P_H-P_{H/2})
		\bigl[F(u)-F(P_{4aH}u)\bigr](r)\dd r
		\right\|_{L^4(J\times\R^2)} .
	\end{equation*}
	Here we can subtract $F(P_{4aH}u)$ because its Fourier support lies in
	$\{|\xi|\le 8a(2\kappa+1)H\}$ and $8a(2\kappa+1)<1/2$.
	The first term is bounded by $\Lambda_N(H)^{-1}$ by \eqref{space}.
	
	To estimate the Duhamel integral, use
	$|F(v)-F(w)|\lesssim_\kappa |v-w|(|v|+|w|)^{2\kappa}$.
	Since $2L\le 4aH$ for sufficiently large $N$, we have
	$P_{4aH}u=P_Lu+P_{4aH}Q_Lu$. Consequently,
	\begin{equation}\label{qwe}
		|F(u)-F(P_{4aH}u)|
		\lesssim_\kappa
		|Q_{4aH}u|
		\bigl(|P_Lu|+|Q_Lu|+|P_{4aH}Q_Lu|\bigr)^{2\kappa}.
	\end{equation}
To estimate the Duhamel integral in $L^4(J\times\R^2)$, pair it with
$K$ of unit norm in $L^{4/3}(J\times\R^2)$. Reversing the order of
integration gives the pairing of $F(u)-F(P_{4aH}u)$ with
\begin{equation*}
	V(r)=\int_{J\cap\{t>r\}}
	S(r-t)(P_H-P_{H/2})^*K(t)\dd t .
\end{equation*}
By the preceding pointwise bound (\ref{qwe}), the absolute value of this pairing
is bounded by 
\begin{equation*}
	\int_J\int_{\R^2}
	|Q_{4aH}u|\,|P_Lu|^{2\kappa}|V|\dd x\dd r
	+
	\int_J\int_{\R^2}
	|Q_{4aH}u|
	\bigl(|Q_Lu|+|P_{4aH}Q_Lu|\bigr)^{2\kappa}|V|\dd x\dd r .
\end{equation*}
By Cauchy--Schwarz and the definition of $Y_{\kappa,L}$, the first
term is bounded by
\begin{equation*}
	Y_{\kappa,L}(Q_{4aH}u;J)\,
	\|(P_Lu)^\kappa V\|_{L^2(J\times\R^2)}.
\end{equation*}
 Applying \eqref{test-transfers}, we can further obtain 
\begin{equation*}
	\|(P_Lu)^\kappa V\|_{L^2(J\times\R^2)}
	\lesssim
	\frac{\log^2(2+H)}{\sqrt H}\,
	\|K\|_{L^{4/3}(J\times\R^2)}.
\end{equation*}
For the second term, the backward inhomogeneous Strichartz estimate
gives $\|V\|_{L^4(J\times\R^2)}\lesssim
\|K\|_{L^{4/3}(J\times\R^2)}$. Placing $Q_{4aH}u$ and $V$ in
$L^4(J\times\R^2)$ and the remaining $2\kappa$ factors in
$L^{4\kappa}(J\times\R^2)$, we bound this term by
\begin{equation*}
	\|Q_{4aH}u\|_{L^4(J\times\R^2)}
	\|Q_Lu\|_{L^{4\kappa}(J\times\R^2)}^{2\kappa}
	\|K\|_{L^{4/3}(J\times\R^2)}.
\end{equation*}
Taking the supremum over $\|K\|_{L^{4/3}(J\times\R^2)}=1$ and
adding the free evolution bound gives
\begin{equation*}
	\|u_H\|_{L^4(J\times\R^2)}
	\lesssim
	\frac{1}{\Lambda_N(H)}
	+\frac{\log^2(2+H)}{\sqrt H}\,Y_{\kappa,L}(Q_{4aH}u;J)
	+\|Q_{4aH}u\|_{L^4(J\times\R^2)}
	\|Q_Lu\|_{L^{4\kappa}(J\times\R^2)}^{2\kappa}.
\end{equation*}
Applying \eqref{sum-annuli} at frequency $4aH$, using
$\Lambda_N(4aH)\sim_{a,s}\Lambda_N(H)$ and
$\|Q_Lu\|_{L^{4\kappa}(J\times\R^2)}^{2\kappa}\le L^{-1}$
from \eqref{boot3}, we obtain
\begin{equation*}
	\|u_H\|_{L^4(J\times\R^2)}
	\lesssim
	\frac{1}{\Lambda_N(H)}
	\left(1+\frac{\log^4(2+H)}{H}
	+\frac{\log(2+H)}{L}\right)
	\lesssim
	\frac{\log(2+H/N)}{\Lambda_N(H)}.
\end{equation*}
This proves \eqref{entire-high-annular} and hence \eqref{above-N}.

\end{proof}

\vspace{7pt}
\subsection{\texorpdfstring{Improving the $L^{4\kappa}$ bound for
		$Q_Lu$}{Improving the spacetime tail}}

Our goal is to prove
$\|Q_Lu\|_{L^{4\kappa}(J\times\R^2)}\lesssim L^{-1/\kappa}$.
Write $v=P_Nu$. Since
\begin{equation*}
	Q_Lu=Q_Lv+Q_LQ_Nu,
\end{equation*}
Lemma~\ref{entire-high} bounds the second term in
$L^{4\kappa}(J\times\R^2)$ by $CN^{-1/\kappa}$.
For the first term, \eqref{gn} and the energy bound in \eqref{boot3}
give
\begin{equation*}
	\|Q_Lv\|_{L^{4\kappa}(J\times\R^2)}^\kappa
	\lesssim_\kappa
	\|\nabla Q_Lv\|_{L^\infty(J;L^2(\R^2))}^{\kappa-1}
	\|Q_Lv\|_{L^4(J\times\R^2)}
	\lesssim_\kappa \|Q_Lv\|_{L^4(J\times\R^2)}.
\end{equation*}
Let $\Pi_r$ be the Fourier multiplier with symbol
$\mathbf 1_{\{|\xi|\ge r\}}$, and write $v_{\ge r}=\Pi_r v$.
Since $Q_Lv=Q_Lv_{\ge L}$ and $Q_L$ is bounded on $L^4(\R^2)$,
it suffices to prove
\begin{equation}\label{tail-low-target}
	\|v_{\ge L}\|_{L^4(J\times\R^2)}\lesssim L^{-1}.
\end{equation}

\begin{proposition}[Corresponding to Proposition 4.7 in \cite{Wang}]
	\label{tail}
	Assume \eqref{boot3} and $|J|\le N^p$. Then
	\begin{equation}\label{tail-improved}
		\|Q_Lu\|_{L^{4\kappa}(J\times\R^2)}
		\lesssim L^{-1/\kappa}.
	\end{equation}
\end{proposition}

\begin{proof}
	By the reduction at the beginning of this subsection, it suffices to
	prove \eqref{tail-low-target}. Write $J=[c,d]$. Since $v=P_Nu$,
	Duhamel's formula gives
	\begin{equation*}
		v_{\ge L}(t)
		=S(t-c)v_{\ge L}(c)
		-\ii\int_c^t S(t-\tau)\Pi_LP_NF(u(\tau))\dd\tau .
	\end{equation*}
	By Strichartz and \eqref{boot3}, the free term satisfies
	\begin{equation*}
		\|S(t-c)v_{\ge L}(c)\|_{L^4(J\times\R^2)}
		\lesssim \|v_{\ge L}(c)\|_{L^2(\R^2)}
		\le L^{-1}\|\nabla v(c)\|_{L^2(\R^2)}
		\lesssim L^{-1}.
	\end{equation*}
	It remains to bound the Duhamel term by $L^{-1}$.
By duality, it suffices to prove
\begin{equation}\label{tail-dual-target}
	\left|\int_J\int_{\R^2}F(u)\overline V\dd x\dd t\right|
	\lesssim L^{-1},
	\qquad
	V(\tau)=\int_\tau^d S(\tau-t)(\Pi_LP_N)^*K(t)\dd t,
\end{equation}
uniformly for $\|K\|_{L^{4/3}(J\times\R^2)}=1$.

Since $V$ has Fourier support in $\{L\le|\xi|\le 2N\}$, only
frequencies at least $L$ in $F(u)$ contribute to the pairing.
To apply \eqref{sum-annuli} to one factor of $u$, take
$B=L/[16(2\kappa+1)]$. The Fourier support of $F(P_Bu)$ lies in
$\{|\xi|\le 2(2\kappa+1)B\}$, so its pairing with $V$ vanishes.
Using
\begin{equation*}
	|F(u)-F(P_Bu)|
	\lesssim_\kappa
	|Q_Bu|\bigl(|P_Lu|^{2\kappa}+|P_Bu|^{2\kappa}
	+|Q_Lu|^{2\kappa}\bigr),
\end{equation*}
we reduce the left-hand side of \eqref{tail-dual-target} to
\begin{equation*}
	\sup_{y\in\R^2}
	\int_J\int_{\R^2}
	|Q_Bu(t,x)|\,|P_Lu(t,x+y)|^{2\kappa}|V(t,x)|
	\dd x\dd t
	+
	\int_J\int_{\R^2}|Q_Bu|\,|Q_Lu|^{2\kappa}|V|
	\dd x\dd t .
\end{equation*}
Indeed, the supremum bounds the term with $P_Lu$ by taking $y=0$.
It also bounds the term with $P_Bu$, since
$P_Bu=P_BP_Lu$ and the convolution kernel $k_B$ of $P_B$ satisfies
\begin{equation*}
	|P_Bu(t,x)|^{2\kappa}
	\le \|k_B\|_{L^1(\R^2)}^{2\kappa-1}
	\int_{\R^2}|k_B(y)|\,|P_Lu(t,x-y)|^{2\kappa}\dd y,
	\qquad \|k_B\|_{L^1(\R^2)}\lesssim 1.
\end{equation*}

For the first term, Cauchy--Schwarz and the definition of
$Y_{\kappa,L}$ give the bound
$ Y_{\kappa,L}(Q_Bu;J)Y_{\kappa,L}(V;J)$.
For the second term, H\"older's inequality gives the bound
\begin{equation*}
	\|Q_Bu\|_{L^4(J\times\R^2)}
	\|Q_Lu\|_{L^{4\kappa}(J\times\R^2)}^{2\kappa}
	\|V\|_{L^4(J\times\R^2)} .
\end{equation*}
It therefore remains to estimate the two norms of $V$.
For $Y_{\kappa,L}(V;J)$, decompose $\Pi_LP_N$ into dyadic annuli.
Only $L/2\le H\le 4N$ contribute. Applying the backward form of \eqref{test-transfers} on each dyadic
annulus and using
$\|K\|_{L^{4/3}(J\times\R^2)}=1$, we obtain
\begin{equation*}
	Y_{\kappa,L}(V;J)
	\lesssim
	\sum_{L/2\le H\le 4N}\frac{\log^2(2+H)}{\sqrt H}
	\lesssim \frac{\log^2(2+N)}{\sqrt L}.
\end{equation*}
Similarly, we can apply (\ref{eq:duhamel-unweighted}) and obtain
$\|V\|_{L^4(J\times\R^2)}\lesssim1$.
Finally, since $B\sim_\kappa L$ and $\Lambda_N(B)=B$,
\eqref{sum-annuli} gives
\begin{equation*}
	Y_{\kappa,L}(Q_Bu;J)\lesssim L^{-3/2}\log^2(2+N),
	\qquad
	\|Q_Bu\|_{L^4(J\times\R^2)}\lesssim L^{-1}\log(2+N).
\end{equation*}
Combining these bounds with
$\|Q_Lu\|_{L^{4\kappa}(J\times\R^2)}^{2\kappa}\le L^{-1}$
from \eqref{boot3}, we obtain
\begin{equation*}
	\left|\int_J\int_{\R^2}F(u)\overline V\dd x\dd t\right|
	\lesssim
	L^{-2}\log^4(2+N)+L^{-2}\log(2+N)
	\lesssim L^{-1}.
\end{equation*}
This proves \eqref{tail-dual-target} and hence  \eqref{tail-low-target}.

\end{proof}

\vspace{7pt}
\subsection{Global well-posedness}\label{continuation}

\begin{proof}[Proof of global well-posedness in Theorem~\ref{main}]
	From persistence of regularity, it suffices to consider $s_c<s<1$. Fix $T>0$ and $R>0$. By
	Lemma~\ref{local}, it suffices to bound
	$\|u\|_{L^\infty([-T,T];H^s(\R^2))}$ uniformly for Schwartz data
	$f$ satisfying $\|f\|_{H^s(\R^2)}\le R$. To apply
	\eqref{variation}, \eqref{y-improved}, and \eqref{tail-improved},
	we choose $\lambda$ and $N$ so that the rescaled datum has modified
	energy at most $1/4$ and the rescaled interval has length at most
	$N^p$.
	
	Write $u_\lambda(t,x)=\lambda^{-1/\kappa}u(t/\lambda^2,x/\lambda)$
	and $f_\lambda=u_\lambda(0)$. By Plancherel and scaling,
	\begin{equation*}
		\|\nabla P_N f_\lambda\|_{L^2(\R^2)}
		+N^{1-s}\bigl\||D|^sQ_N f_\lambda\bigr\|_{L^2(\R^2)}
		\lesssim
		N^{1-s}\lambda^{-(s-s_c)}\|f\|_{\dot H^s(\R^2)} .
	\end{equation*}
    For the potential term in \eqref{energy}, applying
    $\dot W^{1,1}(\R^2)\hookrightarrow L^2(\R^2)$ to
    $|P_N f_\lambda|^{\kappa+1}$ and using H\"older's inequality gives
    \begin{equation*}
    	\|P_N f_\lambda\|_{L^{2\kappa+2}(\R^2)}^{2\kappa+2}
    	\lesssim_\kappa
    	\|P_N f_\lambda\|_{L^{2\kappa}(\R^2)}^{2\kappa}
    	\|\nabla P_N f_\lambda\|_{L^2(\R^2)}^2 .
    \end{equation*}
    By Sobolev embedding and scaling,
    $\|P_N f_\lambda\|_{L^{2\kappa}(\R^2)}
    \lesssim_\kappa \|f_\lambda\|_{\dot H^{s_c}(\R^2)}
    =\|f\|_{\dot H^{s_c}(\R^2)}\le R$. Thus the preceding bound for
    the quadratic terms gives
    \begin{equation*}
    	\mathcal E_N(f_\lambda)
    	\lesssim_{s,\kappa}
    	(R^2+R^{2\kappa+2})N^{2(1-s)}\lambda^{-2(s-s_c)} .
    \end{equation*}
    Then we can take $\lambda=C_R N^{(1-s)/(s-s_c)}$ with $C_R\ge1$ sufficiently
    large in terms of $R,s,\kappa$ and ensure $\mathcal E_N(f_\lambda)\le1/4$.
	Fix
	\begin{equation*}
		p=2+\frac{2(1-s)}{s-s_c}.
	\end{equation*}
	Then $\lambda^2T\le N^p$ for every sufficiently large dyadic $N$,
	uniformly over the chosen ball of data.
	
	For Schwartz data, conservation of mass and energy,
	together with persistence of regularity, gives a smooth solution on
	$[0,\lambda^2T]$. Since $\mathcal E_N(f_\lambda)\le 1/4$ and $\lambda^2T\le N^p$,
	the estimates \eqref{variation}, \eqref{y-improved}, and
	\eqref{tail-improved} strictly improve each bound in \eqref{boot3} for $N$ sufficiently large. The bootstrap argument therefore
	gives \eqref{boot3} for $u_\lambda$ on $[0,\lambda^2T]$. Applying the
	same argument to $\overline{u_\lambda(-t)}$ gives \eqref{boot3} on
	$[-\lambda^2T,0]$.
	
	The quadratic terms in \eqref{energy} control $|D|^s u_\lambda$
	on $|\xi|\ge1$, and mass conservation controls $|\xi|<1$. Hence
	\begin{equation*}
		\sup_{|t|\le\lambda^2T}\|u_\lambda(t)\|_{H^s(\R^2)}
		\lesssim 1+\|f_\lambda\|_{L^2(\R^2)}
		=1+\lambda^{s_c}\|f\|_{L^2(\R^2)} .
	\end{equation*}
	Since $N$ and $\lambda$ were chosen uniformly for
	$\|f\|_{H^s(\R^2)}\le R$, undoing the scaling gives the required
	uniform $H^s(\R^2)$ bound on $[-T,T]$. Lemma~\ref{local} now gives
	a common local lifespan at every point of this interval.
	Approximating an arbitrary datum by Schwartz data and iterating
	continuous dependence over finitely many such intervals gives
	existence, uniqueness, and continuous dependence on $[-T,T]$.
	Since $T$ was arbitrary, this proves global well-posedness for
	$s_c<s<1$.

\end{proof}

\vspace{7pt}
\subsection{Scattering}

\begin{proof}[Proof of scattering in Theorem~\ref{main}]
Let $s>s_c$ and $f\in H^s(\R^2)$, and let $u$ be the global solution
with $u(0)=f$. To prove forward scattering, we show that $S(-t)u(t)$
is Cauchy in $H^s(\R^2)$ as $t\to\infty$. We first reduce this to
finding a time $b$ at which the free evolution from $u(b)$ is small,
and then use the bootstrap bounds from Section~\ref{continuation}
to find such a time.

Take the admissible pair
\begin{equation*}
	q=2(\kappa+1),\qquad r=\frac{2(\kappa+1)}{\kappa}.
\end{equation*}
One can directly check that
\begin{equation*}
	\frac1{\kappa q}=\frac1r-\frac{s_c}{2},
	\qquad
	\frac1{r'}=\frac1r+\frac{2\kappa}{\kappa q},
	\qquad
	\frac1{q'}=\frac{2\kappa+1}{q}.
\end{equation*}
At each fixed time, write
$F(u)=\prod_{j=1}^{2\kappa+1}v_j$, where $\kappa+1$ factors are $u$
and $\kappa$ factors are $\bar u$. By the second identity, iterating
the two-factor fractional Leibniz rule gives
\begin{equation*}
	\bigl\||D|^{s_c}F(u)\bigr\|_{L^{r'}(\R^2)}
	\lesssim_\kappa
	\sum_{j=1}^{2\kappa+1}
	\bigl\||D|^{s_c}v_j\bigr\|_{L^r(\R^2)}
	\prod_{i\ne j}\|v_i\|_{L^{\kappa q}(\R^2)}\lesssim \||D|^{s_c}u\|_{L^r(\R^2)}\|u\|_{L^{\kappa q}(\R^2)}^{2\kappa}.
\end{equation*}
The first identity gives the Sobolev embedding
$\|u\|_{L^{\kappa q}(\R^2)}
\lesssim\||D|^{s_c}u\|_{L^r(\R^2)}$.
Taking $L^{q'}(I)$ in time and using the third identity to apply
H\"older, we obtain
\begin{equation}\label{qaz}
	\bigl\||D|^{s_c}F(u)\bigr\|_{L^{q'}(I;L^{r'}(\R^2))}
	\lesssim_\kappa
	\bigl\||D|^{s_c}u\bigr\|_{L^q(I;L^r(\R^2))}^{2\kappa+1}.
\end{equation}
For $\langle D\rangle^s F(u)$, the fractional Leibniz
rule gives the same sum with $\langle D\rangle^s v_j$ in place of $|D|^{s_c}v_j$. Applying the same Sobolev embedding to the other
$2\kappa$ factors and then H\"older in time gives
\begin{equation}\label{qazz}
	\bigl\|\langle D\rangle^s F(u)\bigr\|_{L^{q'}(I;L^{r'}(\R^2))}
	\lesssim_{s,\kappa}
	\bigl\||D|^{s_c}u\bigr\|_{L^q(I;L^r(\R^2))}^{2\kappa}
	\bigl\|\langle D\rangle^s u\bigr\|_{L^q(I;L^r(\R^2))}.
\end{equation}

Suppose that for some $b>0$ and some sufficiently small
$\delta=\delta(s,\kappa)>0$ we have
\begin{equation}\label{scat-free-small}
	\bigl\||D|^{s_c}S(t-b)u(b)\bigr\|_{L^q([b,\infty);L^r(\R^2))}
	\le\delta.
\end{equation}
On every $I=[b,t_1]$, Duhamel's formula, Strichartz, and \eqref{qaz}
give
\begin{equation*}
	\bigl\||D|^{s_c}u\bigr\|_{L^q(I;L^r(\R^2))}
	\le \delta+C_\kappa
	\bigl\||D|^{s_c}u\bigr\|_{L^q(I;L^r(\R^2))}^{2\kappa+1}.
\end{equation*}
Since this norm is continuous in $t_1$
and vanishes at $t_1=b$, it is bounded by $2\delta$ on every such
interval, for $\delta$ sufficiently small. Thus, from (\ref{qazz}), we obtain
\begin{equation*}
	\bigl\|\langle D\rangle^s u\bigr\|_{L^q(I;L^r(\R^2))}
	\le C\|u(b)\|_{H^s(\R^2)}
	+C_{s,\kappa}(2\delta)^{2\kappa}
	\bigl\|\langle D\rangle^s u\bigr\|_{L^q(I;L^r(\R^2))}.
\end{equation*}
Absorbing the last term to the left gives a bound of
$2C\|u(b)\|_{H^s(\R^2)}$, uniformly in $t_1$. Letting
$t_1\to\infty$ and applying the same product bound on $[b,\infty)$
gives $\langle D\rangle^s F(u)\in L^{q'}([b,\infty);L^{r'}(\R^2))$.
Thus, for $t_2>t_1\ge b$, Duhamel's formula and dual Strichartz give
\begin{equation*}
	\|S(-t_2)u(t_2)-S(-t_1)u(t_1)\|_{H^s(\R^2)}
	\lesssim
	\bigl\|\langle D\rangle^s F(u)
	\bigr\|_{L^{q'}([t_1,\infty);L^{r'}(\R^2))}
	\longrightarrow 0
	\qquad (t_1\to\infty).
\end{equation*}
Hence it remains to prove \eqref{scat-free-small}.

We focus on the case $s_c<s<1$ and the general case follows similarly.
Take $\lambda=C_fN^{(1-s)/(s-s_c)}$ as in
Section~\ref{continuation}. We may work on $[0,T]$ for $T$ equal
to any fixed positive power of $\lambda N$. Indeed, once this power
is specified, $\lambda^2T$ is still a power of $N$ times a constant
depending on $f$. Then we can choose $p$ large enough so that \eqref{boot3} holds for
$u_\lambda$ on $[0,\lambda^2T]$.

For $b\in[T/2,T]$, write
\begin{equation*}
	S(t-b)u(b)
	=S(t)P_{\lambda N}f+S(t-b)Q_{\lambda N}u(b)
	-\ii\int_0^b S(t-\tau)P_{\lambda N}F(u(\tau))\dd\tau .
\end{equation*}
The first term is small uniformly for $b\ge T/2$ as $T\to\infty$,
since $|D|^{s_c}S(t)f\in L^q(\R;L^r(\R^2))$ and $P_{\lambda N}$
is uniformly bounded on $L^r(\R^2)$. For the second term, scaling
and the high-frequency term in \eqref{energy} give, for every
$t\in[0,T]$,
\begin{equation*}
	\|Q_{\lambda N}u(t)\|_{\dot H^{s_c}(\R^2)}
	=\|Q_Nu_\lambda(\lambda^2t)\|_{\dot H^{s_c}(\R^2)}
	\le N^{s_c-s}\|Q_Nu_\lambda(\lambda^2t)\|_{\dot H^s(\R^2)}
	\lesssim N^{s_c-1}.
\end{equation*}
Homogeneous Strichartz therefore makes the second term small
uniformly in $b$. 

Thus, it remains to choose $b$ for the Duhamel integral term.
We first claim that
\begin{equation}\label{scat-forcing}
	\int_0^T\int_{\R^2}|F(u)|\dd x\dd t
	\lesssim_f(\lambda N)^{2\kappa-3}.
\end{equation}
Indeed, mass conservation bounds the $\dot H^{1/2}$ norm of
$P_{\lambda N}u(t)$ by $C_f(\lambda N)^{1/2}$, and the preceding
high-frequency estimate controls the $\dot H^{1/2}$ norm of
$Q_{\lambda N}u(t)$ since $s_c\ge1/2$. 

By H\"older's inequality in space and mass conservation,
\begin{equation*}
	\int_0^T\int_{\R^2}|u|^5\dd x\dd t
	\le \int_0^T
	\|u(t)\|_{L^2(\R^2)}\|u(t)\|_{L^8(\R^2)}^4\dd t
	=\|f\|_{L^2(\R^2)}\|u\|_{L^4([0,T];L^8(\R^2))}^4.
\end{equation*}
To bound the last factor, apply
$\dot H^{1/2}(\R^2)\hookrightarrow L^4(\R^2)$ to $|u(t)|^2$.
Since $\|u(t)\|_{L^8(\R^2)}^2=\||u(t)|^2\|_{L^4(\R^2)}$,
squaring the Sobolev estimate and integrating in time gives
\begin{equation*}
	\|u\|_{L^4([0,T];L^8(\R^2))}^4
	\lesssim
	\bigl\||D|^{1/2}(|u|^2)\bigr\|_{L^2([0,T]\times\R^2)}^2.
\end{equation*}
The planar correlation estimate \cite[Theorem~1.1, (1.17)]{CGT} gives
\begin{equation*}
	\bigl\||D|^{1/2}(|u|^2)\bigr\|_{L^2([0,T]\times\R^2)}
	\lesssim
	\|u\|_{L^\infty([0,T];L^2(\R^2))}
	\sup_{0\le t\le T}\|u(t)\|_{\dot H^{1/2}(\R^2)}.
\end{equation*}
Using mass conservation and the preceding bound
$\sup_{0\le t\le T}\|u(t)\|_{\dot H^{1/2}(\R^2)}
\lesssim_f(\lambda N)^{1/2}$, we conclude that
\begin{equation*}
	\int_0^T\int_{\R^2}|u|^5\dd x\dd t
	\lesssim
	\|f\|_{L^2(\R^2)}^3
	\sup_{0\le t\le T}\|u(t)\|_{\dot H^{1/2}(\R^2)}^2
	\lesssim_f \lambda N.
\end{equation*}

When $\kappa=2$, this is already \eqref{scat-forcing}. For
$\kappa>2$, Bernstein gives
$\|P_{\lambda N}u\|_{L^\infty([0,T]\times\R^2)}\le C_f\lambda N$.
Where $|u|\le 1+2C_f\lambda N$, we can therefore bound
$|u|^{2\kappa+1}$ by $C_f(\lambda N)^{2\kappa-4}|u|^5$.
Where $|u|>1+2C_f\lambda N$, we have $|u|\le2|Q_{\lambda N}u|$
and $|u|>1$, so $|u|^{2\kappa+1}\lesssim_\kappa
|Q_{\lambda N}u|^{4\kappa}$. Since $Q_N=Q_NQ_L$ for $N\ge2L$,
scaling and \eqref{boot3} give
\begin{equation*}
	\|Q_{\lambda N}u\|_{L^{4\kappa}([0,T]\times\R^2)}
	=\|Q_Nu_\lambda\|_{L^{4\kappa}([0,\lambda^2T]\times\R^2)}
	\lesssim L^{-1/(2\kappa)}.
\end{equation*}
Integration over the two sets proves \eqref{scat-forcing}.

Now partition $[T/2,T]$ into $\lfloor\sqrt T\rfloor$ equal intervals.
By \eqref{scat-forcing}, one of them, say $[a,t_*]$, satisfies
\begin{equation}\label{turn}
	t_*-a\sim\sqrt T,\qquad
	\int_a^{t_*}\|F(u(\tau))\|_{L^1(\R^2)}\dd\tau
	\lesssim_f T^{-1/2}(\lambda N)^{2\kappa-3}.
\end{equation}
 Applying
Minkowski's inequality, homogeneous Strichartz, Bernstein, and (\ref{turn}), we obtain
\begin{equation*}
	\left\||D|^{s_c}\int_a^{t_*}
	S(t-\tau)P_{\lambda N}F(u(\tau))\dd\tau
	\right\|_{L^q([t_*,\infty);L^r(\R^2))}
	\le
	\int_a^{t_*}
	\bigl\||D|^{s_c}S(t-\tau)P_{\lambda N}F(u(\tau))
	\bigr\|_{L^q([t_*,\infty);L^r(\R^2))}\dd\tau
\end{equation*}
\begin{equation*}
	\lesssim
	\int_a^{t_*}
	\bigl\||D|^{s_c}P_{\lambda N}F(u(\tau))\bigr\|_{L^2(\R^2)}\dd\tau
	\lesssim
	(\lambda N)^{s_c+1}
	\int_a^{t_*}\|F(u(\tau))\|_{L^1(\R^2)}\dd\tau
	\lesssim_f
	T^{-1/2}(\lambda N)^{s_c+2\kappa-2}.
\end{equation*}
For the integral over $[0,a]$, the dispersive estimate gives the time
factor $(t-\tau)^{-2/q}$ since $1-2/r=2/q$. For each $\tau\in[0,a]$,
its $L^q([t_*,\infty))$ norm is
$\bigl(\int_{t_*}^\infty(t-\tau)^{-2}\dd t\bigr)^{1/q}
=(t_*-\tau)^{-1/q}\le(t_*-a)^{-1/q}\lesssim T^{-1/(2q)}$.
Thus Minkowski's inequality, the dispersive estimate, Bernstein,
and \eqref{scat-forcing} give
\begin{equation*}
	\left\||D|^{s_c}\int_0^a
	S(t-\tau)P_{\lambda N}F(u(\tau))\dd\tau
	\right\|_{L^q([t_*,\infty);L^r(\R^2))}
	\le
	\int_0^a
	\bigl\||D|^{s_c}S(t-\tau)P_{\lambda N}F(u(\tau))
	\bigr\|_{L^q([t_*,\infty);L^r(\R^2))}\dd\tau
\end{equation*}
\begin{equation*}
	\lesssim
	\int_0^a (t_*-\tau)^{-1/q}
	\bigl\||D|^{s_c}P_{\lambda N}F(u(\tau))\bigr\|_{L^{r'}(\R^2)}\dd\tau
	\lesssim
	T^{-1/(2q)}(\lambda N)^{s_c+2/r}
	\int_0^a\|F(u(\tau))\|_{L^1(\R^2)}\dd\tau
\end{equation*}
\begin{equation*}
	\lesssim_f T^{-1/(2q)}(\lambda N)^{s_c+2/r+2\kappa-3}.
\end{equation*}
Since $s_c<1$, $2/r<1$, and $q>1$, the Duhamel term is bounded by
$C_f T^{-1/(2q)}(\lambda N)^{2\kappa-1}$. Taking
$T=(\lambda N)^{4\kappa q}$ reduces this bound to $C_f(\lambda N)^{-1}$.
Since $\lambda=C_fN^{(1-s)/(s-s_c)}$, we can fix $p$ larger than
the power of $N$ in $\lambda^2T$ and then take $N$ sufficiently large.
Thus $\lambda^2T\le N^p$, as required by \eqref{boot3}, and the
Duhamel term together with the two free terms has norm less than
$\delta$. This proves \eqref{scat-free-small} with $b=t_*$.

\end{proof}

\appendix

\section{Bilinear virial estimates}\label{virials}

Appendix~\ref{integrated} uses the estimates below to prove
Lemma~\ref{inputs}. For comparable frequencies we need an $L^4$
estimate, while for separated frequencies we need the gain $D/H$ in
the squared $L^2$ norm of a product. Both follow from the same radial
virial calculation. We then treat the lowest frequencies separately
to obtain a bound uniform under the rescaling in
Section~\ref{continuation}.

Throughout this appendix, $|J|\le N^p$ with $p>0$ fixed. We work
with smooth, spatially decaying functions and write
$b_h=\sup_{t\in J}\|h(t)\|_{L^2(\R^2)}$, and similarly for $g$.

\vspace{7pt}
\subsection{Products of two waves}

\begin{lemma}\label{mass-pair}
	Let $|J|\le N^p$ and let
	$(\ii\partial_t+\Delta)h=G_h$ on $J$. 
	
	\noindent{\rm (i)}
	If $H\ge2$ and
	$\supp\widehat h(t)\subset\{|\xi|\le C_0H\}$ for every $t\in J$,
	then
	\begin{equation}\label{fourth}
		\|h\|_{L^4(J\times\R^2)}^4
		\lesssim_{C_0,p}\log^2(2+N+H)
		\left(
		b_h^4+b_h^2\sup_{z\in\R^2}
		\int_J\int_{\R^2}|h(t,x+z)G_h(t,x)|\dd x\dd t
		\right).
	\end{equation}
	
	\noindent{\rm (ii)}
	Let $(\ii\partial_t+\Delta)g=G_g$ on $J$, $\supp\widehat h(t)\subset\{H/4\le |\xi|\le 4H\}$ and $\supp\widehat g(t)\subset\{|\eta|\le 2D\}$, where $0<2D\le H/8$. Then
	\begin{equation}\label{mass-pair-bound}
		\sup_{d\in\R^2}
		\|h(t,x+d)g(t,x)\|_{L^2(J\times\R^2)}^2
		\lesssim \frac{D}{H}\Biggl(b_h^2b_g^2
	\end{equation}
	\begin{equation*}
		{}+b_g^2\sup_{z\in\R^2}\int_J\int_{\R^2}
		|h(t,x+z)G_h(t,x)|\dd x\dd t
		+b_h^2\sup_{z\in\R^2}\int_J\int_{\R^2}
		|g(t,x+z)G_g(t,x)|\dd x\dd t\Biggr).
	\end{equation*}
\end{lemma}
\begin{proof}
	Let $m\in C_c^\infty(\R^2\setminus\{0\})$ and $R>0$. For each
$t\in J$, define $V$ by its Fourier transform in $(x,y)$,
\begin{equation*}
	\widehat V(t,\xi,\eta)
	=m\!\left(\frac{\xi-\eta}{R}\right)
	\widehat h(t,\xi)\widehat g(t,\eta).
\end{equation*}
Write $\nabla_-=\nabla_x-\nabla_y$ and let $k_R$ be the kernel
of the multiplier $m(\cdot/R)$, so that
\begin{equation}\label{1}
	V(t,x,y)=\int_{\R^2}k_R(w)h(t,x-w)g(t,y+w)\dd w,
\end{equation}
\begin{equation}\label{2}
	\nabla_-V(t,x,y)=\int_{\R^2}\nabla k_R(w)h(t,x-w)g(t,y+w)\dd w .
\end{equation}
We claim that, for every $0<K\le R$,
\begin{equation}\label{relative-weight-bound}
	\sup_{d\in\R^2}\int_J\iint
	\frac{K|V(t,x,y)|^2}{(1+K|x-y+d|)^3}\dd x\dd y\dd t
	\lesssim_m \frac1R\Biggl(b_h^2b_g^2
\end{equation}
\begin{equation*}
	{}+b_g^2\sup_{z\in\R^2}
	\|h(t,x+z)G_h(t,x)\|_{L^1(J\times\R^2)}
	+b_h^2\sup_{z\in\R^2}
	\|g(t,x+z)G_g(t,x)\|_{L^1(J\times\R^2)}\Biggr).
\end{equation*}
Assume \eqref{relative-weight-bound}. To prove \eqref{fourth}, we write
$\|h\|_{L^4(J\times\R^2)}^4=\|h^2\|_{L^2(J\times\R^2)}^2$
and decompose $h(t,x)h(t,y)$ according to $|\xi-\eta|$ before
restricting to $y=x$. With $D_0=(1+|J|)^{-1/2}$, the term
corresponding to $\chi((\xi-\eta)/D_0)$ is the lowest piece, and
the remaining terms are given by $V$ with $g=h$,
$m(\zeta)=\chi(\zeta)-\chi(2\zeta)$, and $R=2^jD_0$ for $j\ge1$.

Since $\chi((\xi-\eta)/(2R))=1$ on the Fourier support of $V$,
we have $V(t,x,x)=\int_{\R^2}\widetilde k_R(w)V(t,x-w,x+w)\dd w$,
where $\widetilde k_R$ is the kernel of $\chi(\cdot/(2R))$ and
$|\widetilde k_R(w)|\lesssim R^2(1+R|w|)^{-4}$.
By Cauchy--Schwarz in $w$ and the change of variables
$(x,w)\mapsto(x-w,x+w)$,
\begin{equation*}
	\int_{\R^2}|V(t,x,x)|^2\dd x
	\lesssim \iint
	\frac{R^2|V(t,x-w,x+w)|^2}{(1+R|w|)^4}\dd w\dd x
	\lesssim \iint
	\frac{R^2|V(t,x,y)|^2}{(1+R|x-y|)^4}\dd x\dd y .
\end{equation*}
After integration in time, we apply \eqref{relative-weight-bound}
with $K=R$, $g=h$. Then one can obtain
\begin{equation*}
	\|V(t,x,x)\|_{L^2(J\times\R^2)}^2
	\lesssim b_h^4+b_h^2\sup_{z\in\R^2}
	\|h(t,x+z)G_h(t,x)\|_{L^1(J\times\R^2)} .
\end{equation*}
For the lowest piece, the same diagonal inequality holds with
$R=D_0$. Finally, $|\xi-\eta|\le2C_0H$
on the Fourier support of $h(t,x)h(t,y)$, so there are
$O_{C_0,p}(\log(2+N+H))$ pieces.
Summing their $L^2(J\times\R^2)$ norms and squaring proves
\eqref{fourth}.

To prove \eqref{mass-pair-bound}, first take $d=0$. The frequency
conditions on $h$ and $g$ give $H/8\le|\xi-\eta|\le5H$ on the
support of $\widehat h(t,\xi)\widehat g(t,\eta)$. Thus, taking
$R=H$ and $m$ equal to one on $\{1/8\le|\zeta|\le5\}$ gives
$V(t,x,y)=h(t,x)g(t,y)$. Since $g=P_{2D}g$, Cauchy--Schwarz
applied to the kernel of $P_{2D}$ gives
\begin{equation*}
	|g(t,x)|^2\lesssim
	\int_{\R^2}\frac{D^2|g(t,y)|^2}{(1+D|x-y|)^4}\dd y .
\end{equation*}
Multiplying by $|h(t,x)|^2$ and integrating, we obtain
\begin{equation*}
	\|hg\|_{L^2(J\times\R^2)}^2
	\lesssim D\int_J\iint
	\frac{D|V(t,x,y)|^2}{(1+D|x-y|)^3}\dd x\dd y\dd t .
\end{equation*}
Now \eqref{relative-weight-bound} with $K=D$ gives the factor
$D/H$. Applying this estimate to $h(t,x+d)$ and $g(t,x)$
proves \eqref{mass-pair-bound}, since translating $h$ and
$G_h$ together preserves the right-hand side.

It remains to prove \eqref{relative-weight-bound}. The equation
for $V$ is $(\ii\partial_t+\Delta_x+\Delta_y)V=G_V$, where
\begin{equation*}
	\widehat{G_V}(t,\xi,\eta)
	=m\!\left(\frac{\xi-\eta}{R}\right)
	\bigl(\widehat{G_h}(t,\xi)\widehat g(t,\eta)
	+\widehat h(t,\xi)\widehat{G_g}(t,\eta)\bigr).
\end{equation*}
The same identities (\ref{1}) and (\ref{2}) hold for $G_V$ and $\nabla_-G_V$
with $h(t,x)g(t,y)$ replaced by
$G_h(t,x)g(t,y)+h(t,x)G_g(t,y)$.
For $\ell=\gamma K$, with $\gamma>0$ to be chosen below, take
\begin{equation*}
	A(w)=(\ell^{-2}+|w|^2)^{1/2},
	\qquad w_\ell(w)=\frac{\ell}{(1+\ell^2|w|^2)^{3/2}} .
\end{equation*}
Direct calculation gives $|\nabla A|\le1$,
$D^2A\ge w_\ell\,{\rm Id}$, and
$|\Delta^2A|\lesssim\ell^2w_\ell$. Fix $d\in\R^2$ and
evaluate the derivatives of $A$ at $x-y+d$. Differentiating
the momentum integral and integrating by parts gives
\begin{equation*}
	\frac{\dd}{\dd t}\iint\nabla A\cdot
	\im(\bar V\nabla_-V)\dd x\dd y
	=2\iint\re(\nabla_-\bar V\cdot D^2A\,\nabla_-V)\dd x\dd y
	-2\iint\Delta^2A\,|V|^2\dd x\dd y
\end{equation*}
\begin{equation}\label{22}
	\qquad
	+\iint\nabla A\cdot\re\bigl(
	\overline{G_V}\nabla_-V-\bar V\nabla_-G_V\bigr)\dd x\dd y
	=:I_1+I_2+I_3 .
\end{equation}
By Plancherel, $\|V(t)\|_{L^2(\R^2\times\R^2)}\lesssim_m b_hb_g$
and $\|\nabla_-V(t)\|_{L^2(\R^2\times\R^2)}
\lesssim_m Rb_hb_g$. Hence each endpoint of the momentum integral
is bounded by $C_mRb_h^2b_g^2$.

In $I_3$, the contribution of $G_h(t,x)g(t,y)$ to
$\overline{G_V}\nabla_-V$ satisfies
\begin{equation*}
	\int_J\left|\iint \nabla A(x-y+d)\cdot\re\left(
	\overline{\int_{\R^2}k_R(w)G_h(t,x-w)g(t,y+w)\dd w}
	\,\nabla_-V(t,x,y)\right)\dd x\dd y\right|\dd t
\end{equation*}
\begin{equation*}
	\le \iint |k_R(w)|\,|\nabla k_R(w')|
	\int_J
	\left(\int_{\R^2}|G_h(t,x)h(t,x+w-w')|\dd x\right)
	\left(\int_{\R^2}|g(t,y)g(t,y+w'-w)|\dd y\right)
	\dd t\dd w\dd w'
\end{equation*}
\begin{equation*}
	\le \|k_R\|_{L^1(\R^2)}\|\nabla k_R\|_{L^1(\R^2)}
	b_g^2\sup_{z\in\R^2}
	\|h(t,x+z)G_h(t,x)\|_{L^1(J\times\R^2)} .
\end{equation*}
The first inequality follows by inserting the identity (\ref{2}) for
$\nabla_-V$, using $|\nabla A|\le1$, and translating $x,y$
by $w,-w$, respectively. For $\bar V\nabla_-G_V$, the same
bound holds with the derivative on $k_R(w)$ instead of
$k_R(w')$. Interchanging $h$ and $g$ bounds the contribution
of $h(t,x)G_g(t,y)$. Since
$\|k_R\|_{L^1(\R^2)}\|\nabla k_R\|_{L^1(\R^2)}\lesssim_m R$,
we obtain
\begin{equation}\label{222}
	\sup_{d\in\R^2}\int_J|I_3|\dd t
	\lesssim_m R\Bigl(
	b_g^2\sup_z\|h(t,x+z)G_h(t,x)\|_{L^1(J\times\R^2)}
	+b_h^2\sup_z\|g(t,x+z)G_g(t,x)\|_{L^1(J\times\R^2)}
	\Bigr).
\end{equation}
To control $I_2$ by $I_1$, choose
$\psi\in C_c^\infty(\R^2\setminus\{0\})$ equal to one on
$\supp m$. Then
\begin{equation*}
	R\widehat V
	=\sum_{j=1}^2
	\frac{-\ii R(\xi_j-\eta_j)}{|\xi-\eta|^2}
	\psi\!\left(\frac{\xi-\eta}{R}\right)
	\widehat{(\partial_{x_j}-\partial_{y_j})V}.
\end{equation*}
Each multiplier has a kernel of uniformly bounded $L^1(\R^2)$
norm in $w$. Cauchy--Schwarz in $w$ and the change of variables
$(x,y)\mapsto(x-w,y+w)$ give
\begin{equation*}
	R^2\sup_d\int_J\iint w_\ell(x-y+d)|V|^2\dd x\dd y\dd t
	\lesssim_m
	\sup_d\int_J\iint w_\ell(x-y+d)|\nabla_-V|^2\dd x\dd y\dd t
	\le \frac12\sup_d\int_J I_1\dd t ,
\end{equation*}
where the last inequality uses $D^2A\ge w_\ell\,{\rm Id}$.
Since $|\Delta^2A|\lesssim\ell^2w_\ell$, we obtain
\begin{equation*}
	\sup_d\int_J|I_2|\dd t
	\lesssim \ell^2\sup_d\int_J\iint
	w_\ell(x-y+d)|V|^2\dd x\dd y\dd t
	\le C_m\frac{\ell^2}{R^2}\sup_d\int_J I_1\dd t .
\end{equation*}
Using $\ell=\gamma K$ and $K\le R$, choose $\gamma$ so that
$C_m\ell^2/R^2\le1/2$. Integrating the momentum identity (\ref{22}) and
using the endpoint bound now gives
\begin{equation*}
	\sup_d\int_J I_1\dd t
	\le 2C_mRb_h^2b_g^2
	+\frac12\sup_d\int_J I_1\dd t
	+\sup_d\int_J|I_3|\dd t .
\end{equation*}
Absorbing the middle term and inserting the estimate (\ref{222}) proves
\eqref{relative-weight-bound}, since
$K(1+K|w|)^{-3}\lesssim_\gamma w_\ell(w)$.
	
\end{proof}

\vspace{7pt}
\subsection{\texorpdfstring{Frequencies below $N^\delta$}{Very low frequencies}}

Fix $0<\delta<1/4$ and $2\le A\le N^\delta$, and let $v=P_Au$.
For sufficiently large $N$, we have $v=P_AP_Nu$. Thus \eqref{energy}
and the uniform $L^1$ kernel bound for $P_A$ give
\begin{equation}\label{elow}
	e(v):=|\nabla v|^2+\frac{|v|^{2\kappa+2}}{\kappa+1},
	\qquad
	\sup_{t\in J}\int_{\R^2}e(v)(t,y)\dd y\lesssim1
	\quad\text{if}\quad
	\sup_{t\in J}\mathcal E_N(u(t))\le1 .
\end{equation}

Write $R_A=P_AF(u)-F(v)$, so that
$(\ii\partial_t+\Delta)v=F(v)+R_A$, and put
\begin{equation*}
	\sigma_A=\im\bigl(\nabla\bar v\cdot\nabla R_A
	+\overline{F(v)}R_A\bigr).
\end{equation*}
For $K\ge1$, let $w_K(z)=(K^{-2}+|z|^2)^{-1/2}$ and write
\begin{equation*}
	C_*=\sup_{d\in\R^2}\int_J\iint
	w_K(x-y+d)e(v)(t,y)|h(t,x)|^2\dd x\dd y\dd t .
\end{equation*}

\begin{lemma}\label{radial}
	Assume $|J|\le N^p$ and $\sup_{t\in J}\mathcal E_N(u(t))\le1$.
	Let $(\ii\partial_t+\Delta)h=G_h$, with
	$\supp\widehat h(t)\subset\{H/4\le|\xi|\le4H\}$ for every $t\in J$.
	If $1\le K\le c_\kappa A$ and
	$H\ge C_{\kappa,p}A\log(2+N+H)$ for sufficiently large
	$C_{\kappa,p}$, then
	\begin{equation}\label{radialbound}
		C_*\lesssim_{\kappa,p}\frac{\log(2+N+H)}{H}
		\Bigl(b_h^2+\sup_{z\in\R^2}
		\|h(t,x+z)G_h(t,x)\|_{L^1(J\times\R^2)}
+b_h^2\|P_{c_\kappa A}\sigma_A\|_{L^1(J\times\R^2)}
		\Bigr).
	\end{equation}
\end{lemma}
\begin{proof}
	To estimate $C_*$, we first use the Fourier support of $h$ to
	recover $Hh$ from $\nabla h$. Choose
	$\psi\in C_c^\infty(\R^2\setminus\{0\})$ equal to one on
	$\{1/4\le|\xi|\le4\}$. Then
	\begin{equation}\label{qwer}
		H\widehat h(t,\xi)=\sum_{j=1}^2
		\frac{-\ii H\xi_j}{|\xi|^2}\psi(\xi/H)
		\widehat{\partial_jh}(t,\xi).
	\end{equation}
	Each multiplier has a uniformly bounded $L^1$ kernel.
	Cauchy--Schwarz in the kernel and translation in $x$ give
	\begin{equation*}
		H^2C_*\lesssim
		\sup_{d\in\R^2}\int_J\iint
		w_K(x-y+d)e(v)(t,y)|\nabla h(t,x)|^2\dd x\dd y\dd t .
	\end{equation*}
	It suffices to estimate the integral on the right for $d=0$.
	Indeed, changing variables $x\mapsto x+d$ replaces $h(t,x)$
	and $G_h(t,x)$ by $h(t,x-d)$ and $G_h(t,x-d)$. This preserves
	$b_h$, $C_*$, and the supremum over $z$ in \eqref{radialbound}.
	
	In estimating $H^2C_*$, a contribution of $O(Hb_h^2)$ is
	acceptable, since division by $H^2$ gives $O(b_h^2/H)$ in
	\eqref{radialbound}. We first determine how far from $x=y$ this
	bound follows directly from \eqref{elow}. For any $R>0$, we have
	$w_K(x-y)\le R^{-1}$ on $|x-y|>R$, and hence
	\begin{equation*}
		\int_J\iint_{|x-y|>R}
		w_K(x-y)e(v)(t,y)|\nabla h(t,x)|^2\dd x\dd y\dd t
		\le \frac1R\int_J
		\left(\int_{\R^2}e(v)(t,y)\dd y\right)
		\|\nabla h(t)\|_{L^2(\R^2)}^2\dd t
		\lesssim\frac{|J|H^2}{R}b_h^2 .
	\end{equation*}
	Thus any $R\ge |J|H$ gives the required bound on $|x-y|>R$.
	On $|x-y|\le R$, we will use the momentum equation for $h$ with
	a radial weight $a$ satisfying $D^2a(z)\gtrsim w_K(z){\rm Id}$
	for $|z|\le R$.
	
	To construct $a$, choose a nonnegative radial Schwartz function
	$\varphi$ with integral one, $\varphi(0)>0$, and
	$\supp\widehat\varphi\subset\{|\xi|\le1\}$. For $D>0$, put
	\begin{equation*}
		a_D(z)=\int_{\R^2}(D^{-2}+|z-y|^2)^{1/2}
		D^2\varphi(Dy)\dd y .
	\end{equation*}
	The least eigenvalue of the Hessian of $(D^{-2}+|z|^2)^{1/2}$ is
	$D(1+D^2|z|^2)^{-3/2}$. Thus $a_D$ is convex, and restricting the
	convolution to $|y|\le D^{-1}$ gives
	\begin{equation*}
		D^2a_D(z)\gtrsim_\varphi \frac{D}{(1+D|z|)^3}{\rm Id}.
	\end{equation*}
	For $|z|\le K^{-1}$, taking $D=K$ gives the desired lower bound.
	For $|z|>K^{-1}$, we have $w_K(z)\sim |z|^{-1}$, so the same
	bound follows by taking $D$ with $D|z|\sim1$. We therefore take
	the least integer $m\ge0$ such that $R=2^m/K\ge |J|H$ and set
	\begin{equation*}
		a:=\sum_{j=0}^m a_{2^{-j}K}.
	\end{equation*}
	For every $K^{-1}<|z|\le R$, one of these scales satisfies
	$2^{-j}K|z|\sim1$. Since the Hessian of every summand is
	nonnegative and $\supp\widehat{\nabla a_D}\subset\{|\xi|\le D\}$
	by construction, we obtain
	\begin{equation}\label{fixed-weight}
		D^2a\ge0,\qquad
		D^2a(z)\gtrsim w_K(z){\rm Id}\quad (|z|\le R),\qquad
		\supp\widehat{\nabla a}\subset\{|\xi|\le K\}.
	\end{equation}
	The choice of $m$, together with $|J|\le N^p$ and
	$K\le c_\kappa N^\delta$, gives
	$m+1\lesssim 1+\log(2+K|J|H)\lesssim_{\kappa,p}\log(2+N+H)$.
	Each $\nabla a_D$ has $L^\infty(\R^2)$ norm at most one.
	Direct calculations also give
	$|D^2a_D(z)|+D^{-2}|\Delta^2a_D(z)|\lesssim D/(1+D|z|)$.
	Since $D/(1+D|z|)\lesssim w_K(z)$ for $D\le K$, it follows that
	\begin{equation*}
		\|\nabla a\|_{L^\infty(\R^2)}\le m+1,\qquad
		|D^2a(z)|\lesssim(m+1)w_K(z),\qquad
		|\Delta^2a(z)|\lesssim K^2w_K(z).
	\end{equation*}
	
	To obtain the integral of $e(v)|\nabla h|^2$ on $|x-y|\le R$,
	pair $e(v)$ with $p_h=\im(\bar h\nabla h)$ and define
	\begin{equation*}
		\mathcal M(t):=\iint e(v)(t,y)\nabla a(x-y)\cdot p_h(t,x)
		\dd x\dd y .
	\end{equation*}
    Substituting $(\ii\partial_t+\Delta)v=F(v)+R_A$ in
    $\partial_t e(v)$ gives
    \begin{equation*}
    	\partial_t e(v)=-2\operatorname{div}j+2\sigma_A,\qquad
    	j=\im\left(\sum_{l=1}^2\partial_l\bar v\,\nabla\partial_lv
    	+\overline{F(v)}\nabla v\right).
    \end{equation*}
    Similarly, differentiating $(p_h)_l=\im(\bar h\,\partial_lh)$
    and substituting $(\ii\partial_t+\Delta)h=G_h$ give, for $l=1,2$,
    \begin{equation*}
    	\partial_t(p_h)_l
    	=-2\sum_{k=1}^2\partial_k
    	\re(\partial_l\bar h\,\partial_kh)
    	+\frac12\partial_l\Delta|h|^2
    	+\re(\overline{G_h}\,\partial_lh-\bar h\,\partial_lG_h).
    \end{equation*}
    Using these two identities to differentiate the factors $e(v)(t,y)$
    and $p_h(t,x)$ in $\mathcal M$, and integrating by parts in $y$
    and $x$, respectively, we obtain
    \begin{equation*}
    	\frac{\dd\mathcal M}{\dd t}(t)
    	=2\iint e(v)\re(\nabla\bar h\cdot D^2a\,\nabla h)
    	-\frac12\iint e(v)\Delta^2a\,|h|^2
    	-2\iint p_h\cdot D^2a\,j
    \end{equation*}
    \begin{equation*}
    	\qquad
    	+2\iint\sigma_A\nabla a\cdot p_h
    	+\iint e(v)\nabla a\cdot
    	\re(\overline{G_h}\nabla h-\bar h\nabla G_h)
    	=:I_1+I_2+I_3+I_4+I_5 .
    \end{equation*}
	Here $v,R_A$ are evaluated at $(t,y)$, $h,G_h$ at $(t,x)$,
	and the derivatives of $a$ at $x-y$. By \eqref{fixed-weight},
	$I_1$ controls the integral on $|x-y|\le R$. Adding the bound
	on $|x-y|>R$ gives
	\begin{equation*}
		\int_J\iint w_K(x-y)e(v)(t,y)|\nabla h(t,x)|^2
		\dd x\dd y\dd t
		\lesssim \int_J I_1\dd t+Hb_h^2 .
	\end{equation*}
	It remains to estimate the endpoints of $\mathcal M$ and the terms
	$I_2,\ldots,I_5$. By \eqref{elow},
	$\|p_h(t)\|_{L^1(\R^2)}\le
	\|h(t)\|_{L^2(\R^2)}\|\nabla h(t)\|_{L^2(\R^2)}\lesssim Hb_h^2$,
	and the bounds on $\nabla a$ and $\Delta^2a$, we have
	\begin{equation*}
		\sup_{t\in J}|\mathcal M(t)|\lesssim(m+1)Hb_h^2,\qquad
		\int_J|I_2|\dd t\lesssim K^2C_* .
	\end{equation*}
	
	For $I_3$, write
	\begin{equation*}
		j=\sum_g\im(\bar g\nabla g),\qquad e(v)=\sum_g|g|^2,\qquad
		g\in\left\{\partial_1v,\partial_2v,
		\frac{v^{\kappa+1}}{\sqrt{\kappa+1}}\right\}.
	\end{equation*}
	Using $|D^2a|\lesssim(m+1)w_K$ and Cauchy--Schwarz gives
	\begin{equation*}
		\int_J|I_3|\dd t
		\lesssim(m+1)\sum_g
		\left(\int_J\iint w_K(x-y)|\nabla h(t,x)|^2|g(t,y)|^2
		\dd x\dd y\dd t\right)^{1/2}
	\end{equation*}
	\begin{equation*}
		\hspace{3cm}\times
		\left(\int_J\iint w_K(x-y)|h(t,x)|^2|\nabla g(t,y)|^2
		\dd x\dd y\dd t\right)^{1/2}.
	\end{equation*}
	In the first integral, the differentiated cutoff on $h$ has
	$L^1$ kernel norm $O(H)$. Cauchy--Schwarz in this kernel gives
	\begin{equation*}
		\int_J\iint w_K(x-y)|\nabla h(t,x)|^2|g(t,y)|^2\dd x\dd y\dd t
		\lesssim H^2\sup_{z\in\R^2}\int_J\iint
		w_K(x-y+z)|h(t,x)|^2|g(t,y)|^2\dd x\dd y\dd t
		\le H^2C_* ,
	\end{equation*}
	where the last inequality uses $|g|^2\le e(v)$. In the second
	integral the derivative falls on $g$, whose frequencies are at
	most $2(\kappa+1)A$. Applying the same argument in $y$ gives
	$C_\kappa A^2C_*$. Thus
	\begin{equation*}
		\int_J|I_3|\dd t\lesssim_\kappa(m+1)HA C_* .
	\end{equation*}
	
	For $I_4$, the Fourier support of $\nabla a$ in
	\eqref{fixed-weight} and $K\le c_\kappa A$ allow us to replace
	$\sigma_A$ by $P_{c_\kappa A}\sigma_A$ in the $y$ integral.
	Using $\|\nabla a\|_{L^\infty(\R^2)}\le m+1$ and
	$\|p_h(t)\|_{L^1(\R^2)}\lesssim Hb_h^2$, we obtain
	\begin{equation*}
		\int_J|I_4|\dd t
		\lesssim(m+1)Hb_h^2
		\|P_{c_\kappa A}\sigma_A\|_{L^1(J\times\R^2)} .
	\end{equation*}
	For $I_5$, integrating $e(v)$ in $y$ and using \eqref{elow}
	give
	\begin{equation*}
		\int_J|I_5|\dd t
		\lesssim(m+1)\int_J\int_{\R^2}
		\bigl(|G_h||\nabla h|+|h||\nabla G_h|\bigr)\dd x\dd t
		\lesssim(m+1)H\sup_{z\in\R^2}
		\|h(t,x+z)G_h(t,x)\|_{L^1(J\times\R^2)} .
	\end{equation*}
	Integrating the identity for $\dd\mathcal M/\dd t$ on $J$ gives
	\begin{equation*}
		\int_J I_1\dd t
		\le 2\sup_{t\in J}|\mathcal M(t)|
		+\sum_{i=2}^5\int_J|I_i|\dd t .
	\end{equation*}
	The bounds on the right hold uniformly when $h(t,x),G_h(t,x)$
	are replaced by $h(t,x-d),G_h(t,x-d)$. Substituting them in the
	estimate for the weighted integral of $e(v)|\nabla h|^2$ and
	taking the supremum over $d$ therefore gives
	\begin{equation*}
		H^2C_*\lesssim_\kappa(m+1)H
		\Bigl(b_h^2+\sup_{z\in\R^2}
		\|h(t,x+z)G_h(t,x)\|_{L^1(J\times\R^2)}
		+b_h^2\|P_{c_\kappa A}\sigma_A\|_{L^1(J\times\R^2)}\Bigr)
	+\bigl((m+1)AH+K^2\bigr)C_* .
	\end{equation*}
	Since $m+1\lesssim_{\kappa,p}\log(2+N+H)$ and $K\le c_\kappa A$,
	the hypothesis on $H$ makes the last term at most $H^2C_*/2$,
	including the implicit constant. Absorbing it and dividing by
	$H^2$ proves \eqref{radialbound}.

\end{proof}
\begin{remark}
	 The radial weights $a_D$ chosen above are used in the author's earlier work
	\cite{Wang}. The above argument adapts the bilinear virial approach
	of that work by pairing the low-frequency energy density
	with the high-frequency momentum.
\end{remark}

\begin{lemma}
	Let $h$ be as in Lemma~\ref{radial}, and let $1\le K\le A/2$.
	For dyadic $K\ge2$,
	\begin{equation}\label{recoverann}
		\sup_{d\in\R^2}
		\|h(t,x+d)u_K(t,x)\|_{L^2(J\times\R^2)}^2
		\lesssim K^{-1}C_* .
	\end{equation}
	For $g=P_Ku$, and also for $g=u_K$ when $K\ge2$ is dyadic,
	\begin{equation}\label{recovergrp}
		\sup_{d\in\R^2}
		\|h(t,x+d)g(t,x)^\kappa\|_{L^2(J\times\R^2)}^2
		\lesssim_\kappa
		\|g\|_{L^\infty(J\times\R^2)}^{\kappa-2}C_* .
	\end{equation}
\end{lemma}

\begin{proof}
	For \eqref{recoverann}, 
	we have $u_K=(P_K-P_{K/2})v$, since $2K\le A$. 
	On this annulus, $u_K$ can be expressed as a sum
	of convolutions of $\partial_jv$, $j=1,2$ (see (\ref{qwer})). Then Cauchy--Schwarz gives
	\begin{equation*}
		|u_K(t,x)|^2
		\lesssim K^{-2}\int_{\R^2}
		\frac{K^2|\nabla v(t,y)|^2}{(1+K|x-y|)^4}\dd y
		\lesssim K^{-1}\int_{\R^2}w_K(x-y)e(v)(t,y)\dd y .
	\end{equation*}
	Multiplying by $|h(t,x+d)|^2$, integrating, and taking the
	supremum over $d$ proves \eqref{recoverann}.
	
	For \eqref{recovergrp}, putting $\kappa-2$ factors of $|g|$ in
	$L^\infty(J\times\R^2)$ reduces the proof to the pointwise bound
	\begin{equation}\label{asdfg}
		|g(t,x)|^{\kappa+2}
		\lesssim_\kappa\int_{\R^2}w_K(x-y)e(v)(t,y)\dd y .
	\end{equation}
	To obtain it, integrate the radial derivative of
	$|v(t,x+r\theta)|^{\kappa+2}$ from $r=0$ to infinity and average
	over $\theta\in\mathbb S^1$. Since 
	$|v|^{\kappa+1}|\nabla v|\lesssim_\kappa e(v)$, we can obtain
	\begin{equation}\label{asdf}
		|v(t,x)|^{\kappa+2}
		\lesssim_\kappa\int_{\R^2}
		\frac{|v(t,y)|^{\kappa+1}|\nabla v(t,y)|}{|x-y|}\dd y
		\lesssim_\kappa\int_{\R^2}\frac{e(v)(t,y)}{|x-y|}\dd y .
	\end{equation}
	Since $2K\le A$, we have $g=P_Kv$ or $g=(P_K-P_{K/2})v$.
	H\"older's inequality in the corresponding convolution kernel
	gives
	\begin{equation*}
		|g(t,x)|^{\kappa+2}
		\lesssim_\kappa\int_{\R^2}
		\frac{K^2|v(t,z)|^{\kappa+2}}{(1+K|x-z|)^4}\dd z .
	\end{equation*}
	Substituting the preceding bound (\ref{asdf}) for $|v(t,z)|^{\kappa+2}$
	and using
	\begin{equation*}
		\int_{\R^2}\frac{K^2}{(1+K|z-w|)^4}\frac{\dd w}{|w|}
		\lesssim (K^{-2}+|z|^2)^{-1/2}=w_K(z)
	\end{equation*}
	proves the required pointwise bound (\ref{asdfg}). Multiplying by
	$\|g\|_{L^\infty(J\times\R^2)}^{\kappa-2}|h(t,x+d)|^2$, integrating, and taking the supremum over $d$ prove
	\eqref{recovergrp}.
	
\end{proof}

\vspace{10pt}
\section{Proof of the annular estimates and the frequency sum}\label{integrated}

In this appendix, we prove Lemma~\ref{inputs}. The $L^4$ bound in
\eqref{main-ann} follows from \eqref{fourth} with $h=u_H$.
For the weighted bounds in \eqref{main-ann} and \eqref{free-test},
we use \eqref{mass-pair-bound} for the dyadic low-frequency
factors and \eqref{radialbound}, together with
\eqref{recoverann} and \eqref{recovergrp}, for the very low
frequencies. Here we take $h=u_H$ and $h=S(t)f$, respectively.
These estimates from Appendix~\ref{virials} contain forcing
errors, which must still be bounded. We first reduce them to
sums of the integrals defined in \eqref{terms}; the bounds for
these sums, including \eqref{main-many}, will be proved below.

\vspace{7pt}
\subsection{Reduction of the error terms}

For $h=u_H$, the forcing is $G_h=(P_H-P_{H/2})F(u)$.
We first prove
\begin{equation}\label{annular-forcing-error}
	\sup_{d\in\R^2}\int_J\int_{\R^2}
	|u_H(t,x+d)|\,|(P_H-P_{H/2})F(u(t))(x)|\dd x\dd t
	\lesssim_\kappa \sum_{N_1\ge cH}\mathcal I(N_1),
\end{equation}
for $H$ sufficiently large depending only on $\kappa$, where
$c>0$ also depends only on $\kappa$. This bounds the forcing
error appearing in \eqref{fourth}, \eqref{mass-pair-bound},
and \eqref{radialbound}. For $h=S(t)f$, this error vanishes.

Expand the $2\kappa+1$ inputs of $F(u)$ into dyadic pieces.
A nonzero contribution to $P_H-P_{H/2}$ contains an input
of frequency $\gtrsim_\kappa H$. If the largest input frequency
is comparable to $H$, the exterior factor $u_H$ supplies a
second comparable frequency. If it is much larger than $H$,
another input must have comparable frequency, since the output
has frequency at most $2H$. Thus the $2\kappa+2$ factors,
including $u_H$, satisfy the restriction in \eqref{terms},
with $N_1\ge cH$. Integrating the absolute value of the kernel
of $P_H-P_{H/2}$ proves \eqref{annular-forcing-error}: its
$L^1$ norm is uniformly bounded, and \eqref{terms} allows
the translations of the factors introduced by the kernel.

To apply \eqref{radialbound}, we also need to control its
low-frequency energy error. We prove
\begin{equation}\label{low-energy-forcing-error}
	\|P_{c_\kappa A}\sigma_A\|_{L^1(J\times\R^2)}
	\lesssim_\kappa
	A^2\log^{2\kappa}(2+A)
	\sum_{N_1\ge cA}\mathcal I(N_1),
	\qquad 8(4\kappa+2)\le A\le N^\delta .
\end{equation}
By the definition of $\sigma_A$, it suffices to estimate
\begin{equation*}
	\|P_{c_\kappa A}\im(\nabla\bar v\cdot\nabla R_A)
	\|_{L^1(J\times\R^2)}
	+
	\|P_{c_\kappa A}\im(\overline{F(v)}R_A)
	\|_{L^1(J\times\R^2)} .
\end{equation*}

Since $v=P_Au$ and $R_A=P_AF(u)-F(P_Au)$, a dyadic term in
$R_A$ vanishes if all its input radii are smaller than
$A/[2(2\kappa+1)]$. Order all the input radii in either
product defining $\sigma_A$ as $N_1\ge N_2\ge\cdots$.
Every surviving term therefore has
$N_1\ge A/[2(2\kappa+1)]$. Moreover, the output of
$P_{c_\kappa A}$ has frequency at most $2c_\kappa A$, so $N_2\ge N_1/[{100(4\kappa+2)}]$ for $c_\kappa$
sufficiently small, which verifies the restriction in \eqref{terms}.

The product $\nabla\bar v\cdot\nabla R_A$ contains
$2\kappa+2$ factors. Since $v$ and $R_A$ have Fourier support
in balls of radius $O_\kappa(A)$, the two derivatives cost
$O_\kappa(A^2)$ in the $L^1$ norms of their convolution
kernels. Integrating these kernels and the kernel of $P_{c_{\kappa}A}$,
using the translation supremum in \eqref{terms}, gives
\begin{equation*}
	\|P_{c_\kappa A}\im(\nabla\bar v\cdot\nabla R_A)
	\|_{L^1(J\times\R^2)}
	\lesssim_\kappa
	A^2\sum_{N_1\ge cA}\mathcal I(N_1).
\end{equation*}

The product $\overline{F(v)}R_A$ contains $4\kappa+2$ factors,
at least $2\kappa+1$ of which have dyadic radii at most $4A$.
Put the smallest $2\kappa$ factors in
$L^\infty(J\times\R^2)$ and sum their radii using
\eqref{space}; each sum costs $O(\log(2+A))$.
The remaining $2\kappa+2$ factors include the two largest
radii and satisfy the restriction in \eqref{terms}.
Integrating the kernel of $P_{c_{\kappa}A}$ again therefore gives
\begin{equation*}
	\|P_{c_\kappa A}\im(\overline{F(v)}R_A)
	\|_{L^1(J\times\R^2)}
	\lesssim_\kappa
	\log^{2\kappa}(2+A)
	\sum_{N_1\ge cA}\mathcal I(N_1).
\end{equation*}
Combining these estimates proves
\eqref{low-energy-forcing-error}.

The following lemma proves \eqref{main-many} and bounds the frequency
sums needed to control the errors in the proofs of \eqref{main-ann}
and \eqref{free-test}.
\begin{lemma}\label{error-sum}
	Under the hypotheses of Lemma~\ref{inputs}, fix the $\delta$
	of Appendix~\ref{virials} and put
	\begin{equation*}
		\omega_N(R)=\min\{1,(R/N^\delta)^{2(p+4)/\delta}\}.
	\end{equation*}
	For all sufficiently large $N$,
	\begin{equation}\label{sum-small}
		\sum_{N_1\ge2}\omega_N(N_1)\Lambda_N(N_1)^2
		\mathcal I(N_1)\le N^{-\delta/3}.
	\end{equation}
	Moreover, \eqref{main-many} holds.
\end{lemma}

\begin{proof}
	We first prove \eqref{sum-small}; the bounds obtained for
	$N_1>8(4\kappa+2)N$ will also give \eqref{main-many}.
	All sums below are over dyadic radii.
	
	For $N_1\le N^{\delta/2}$, we have
	$\omega_N(N_1)\le N^{-(p+4)}$ and
	$\Lambda_N(N_1)^2=N_1^2\le N^\delta$.
	Each factor in \eqref{terms} is then a projection of $P_Nu$,
	so \eqref{energy} and \eqref{boot3} bound its
	$L^\infty(J;L^{2\kappa+2}(\R^2))$ norm by a constant.
	H\"older's inequality and $|J|\le N^p$ give
	\begin{equation*}
		\sum_{2\le N_1\le N^{\delta/2}}
		\omega_N(N_1)\Lambda_N(N_1)^2\mathcal I(N_1)
		\lesssim
		N^{-(p+4)}N^\delta N^p\log^{2\kappa+2}(2+N)
		\lesssim N^{-2}.
	\end{equation*}
	
	For the remaining frequencies, we use a continuity argument.
    The left-hand side of
	\eqref{sum-small} vanishes on an interval of length zero and
	is continuous in its right endpoint.
	Assume \eqref{sum-small}. Since $\omega_N$ and $\Lambda_N$
	are increasing and comparable under a fixed dilation,
	\begin{equation}\label{weighted-error-tail}
		\sum_{N_1\ge cR}\mathcal I(N_1)
		\lesssim
		\frac{N^{-\delta/3}}
		{\omega_N(R)\Lambda_N(R)^2}.
	\end{equation}
	Note that the left-hand side of (\ref{weighted-error-tail}) appears in the right-hand side of (\ref{annular-forcing-error}) and (\ref{low-energy-forcing-error}).
	We will use this bound for the errors in Appendix~\ref{virials}
	and improve \eqref{sum-small} by a factor of two.
	
	Fix $N_1>N^{\delta/2}$. In each product in \eqref{terms},
	the arithmetic--geometric mean inequality gives
	\begin{equation*}
		|u_{N_1}u_{N_2}|\prod_{i=3}^{2\kappa+2}|u_{N_i}|
		\lesssim
		\left(|u_{N_1}|^2+|u_{N_2}|^2\right)
		\sum_{i=3}^{2\kappa+2}|u_{N_i}|^{2\kappa},
	\end{equation*}
	with the original translations retained in each factor.
	After translating the spatial variable, it therefore suffices
	to estimate
	\begin{equation*}
		\sup_{d\in\R^2}\int_J\int_{\R^2}
		|u_H(t,x+d)|^2|u_D(t,x)|^{2\kappa}\dd x\dd t,
		\qquad H\in\{N_1,N_2\},\quad 1\le D\le N_1 .
	\end{equation*}
	The restriction in \eqref{terms} gives $H\sim_\kappa N_1$.
	To apply \eqref{radialbound} when $D$ is small, choose
	\begin{equation*}
		A=\min\left\{N^\delta,\,
		\frac{N_1}{C\log(2+N+N_1)}\right\},
	\end{equation*}
	where $C$ is sufficiently large depending on the fixed
	parameters. Then the separation hypothesis of
	Lemma~\ref{radial} holds for both choices of $H$, and
	$A\ge8(4\kappa+2)$ for sufficiently large $N$.
	
	If $D\le c_\kappa A$, apply \eqref{recovergrp} with $K=D$
	and $g=u_D$.
	By \eqref{space},
	$\|u_D\|_{L^\infty(J\times\R^2)}\lesssim1$.
	The energy bound gives $b_{u_H}^2\lesssim\Lambda_N(H)^{-2}$,
	and \eqref{annular-forcing-error} and
	\eqref{weighted-error-tail} bound its forcing error.
	For the other error in \eqref{radialbound},
	\eqref{low-energy-forcing-error} and $\Lambda_N(A)=A$ give
	\begin{equation*}
		\|P_{c_\kappa A}\sigma_A\|_{L^1(J\times\R^2)}
		\lesssim
		\frac{N^{-\delta/3}\log^{2\kappa}(2+A)}{\omega_N(A)}
		\lesssim \frac1{\omega_N(A)} .
	\end{equation*}
	Since $\omega_N(H)\gtrsim\omega_N(A)$, substitution in
	\eqref{radialbound} yields
	\begin{equation*}
		\omega_N(A)\Lambda_N(N_1)^2
		\sup_d\int_J\int_{\R^2}
		|u_H(t,x+d)|^2|u_D(t,x)|^{2\kappa}\dd x\dd t
		\lesssim \frac{\log(2+N+N_1)}{N_1}.
	\end{equation*}
	
	If $c_\kappa A<D\le H/16$, apply \eqref{mass-pair-bound}
	to $u_Hu_D$ and put the remaining $2\kappa-2$ factors in
	$L^\infty(J\times\R^2)$. For $R=H,D$, the energy bound, (\ref{annular-forcing-error}) and 
	\eqref{weighted-error-tail} give
	\begin{equation*}
		b_{u_R}^2\lesssim\Lambda_N(R)^{-2},\qquad
		\sup_d\int_J\int_{\R^2}
		|u_R(t,x+d)|\,|(P_R-P_{R/2})F(u(t))(x)|\dd x\dd t
		\lesssim
		\frac1{\omega_N(A)\Lambda_N(R)^2}.
	\end{equation*}
	In \eqref{mass-pair-bound}, each forcing error is
	multiplied by the squared mass of the other factor. Hence
	\eqref{space} gives
	\begin{equation*}
		\omega_N(A)\Lambda_N(N_1)^2
		\sup_d\int_J\int_{\R^2}
		|u_H(t,x+d)|^2|u_D(t,x)|^{2\kappa}\dd x\dd t
		\lesssim
		\frac{D}{H\Lambda_N(D)^2}
		\left(\frac{D}{\Lambda_N(D)}\right)^{2\kappa-2}
		=\frac1{HD}
		\left(\frac{D}{\Lambda_N(D)}\right)^{2\kappa}.
	\end{equation*}
	
	If $D>H/16$, then $D\sim_\kappa H\sim_\kappa N_1$.
	By \eqref{fourth} and the same mass and forcing bounds,
	\begin{equation*}
		\|u_R\|_{L^4(J\times\R^2)}^2
		\lesssim
		\frac{\log(2+N+N_1)}
		{\Lambda_N(R)^2\omega_N(A)^{1/2}},
		\qquad R=H,D .
	\end{equation*}
	Using
	\begin{equation*}
		\sup_d\int_J\int_{\R^2}
		|u_H(t,x+d)|^2|u_D(t,x)|^{2\kappa}\dd x\dd t
		\le
		\|u_H\|_{L^4(J\times\R^2)}^2
		\|u_D\|_{L^4(J\times\R^2)}^2
		\|u_D\|_{L^\infty(J\times\R^2)}^{2\kappa-2},
	\end{equation*}
	we obtain from \eqref{space}
	\begin{equation*}
		\omega_N(A)\Lambda_N(N_1)^2
		\sup_d\int_J\int_{\R^2}
		|u_H(t,x+d)|^2|u_D(t,x)|^{2\kappa}\dd x\dd t
		\lesssim
		\frac{\log^2(2+N+N_1)}{N_1^2}
		\left(\frac{N_1}{\Lambda_N(N_1)}\right)^{2\kappa}.
	\end{equation*}
	
	For fixed $N_1$, the restriction in \eqref{terms} permits
	$O_\kappa(1)$ choices for $N_2$ and at most
	$O_\kappa(\log^{2\kappa}(2+N_1))$ choices for the other
	radii. Summing the preceding three estimates therefore gives
	\begin{equation}\label{summand}
		\omega_N(A)\Lambda_N(N_1)^2\mathcal I(N_1)
		\lesssim
		\log^{2\kappa+2}(2+N+N_1)
		\left[
		\frac1{N_1}
		+\frac1{N_1^2}
		\left(\frac{N_1}{\Lambda_N(N_1)}\right)^{2\kappa}
		\right].
	\end{equation}
	
	The weight required in \eqref{sum-small} is recovered using
	\begin{equation*}
		\frac{\omega_N(N_1)}{\omega_N(A)}
		\le \bigl(C\log(2+N+N_1)\bigr)^{2(p+4)/\delta}.
	\end{equation*}
	The second term in brackets in \eqref{summand} equals
	$N_1^{-2}$ for $N_1\le N$, while for $N_1>N$ it equals $N^{-2}(N_1/N)^{-2\kappa(s-s_c)}$.

	Since $s>s_c$, both terms are summable over dyadic $N_1$,
	even with the logarithmic factors. Thus
	\begin{equation*}
		\sum_{N_1\ge2}
		\omega_N(N_1)\Lambda_N(N_1)^2\mathcal I(N_1)
		\lesssim
		N^{-2}+N^{-\delta/2}\log^C(2+N)
		\le \tfrac12N^{-\delta/3}
	\end{equation*}
	for sufficiently large $N$, where $C$ depends only on the
	fixed parameters. This closes the continuity argument.
	
	Finally, if $N_1>8(4\kappa+2)N$, then $A=N^\delta$ and
	$\omega_N(A)=1$ for sufficiently large $N$.
	Summing \eqref{summand} directly over this range gives
	\begin{equation*}
		\sum_{N_1>8(4\kappa+2)N}
		\Lambda_N(N_1)^2\mathcal I(N_1)
		\lesssim
		N^{-1}\log^{2\kappa+2}(2+N),
	\end{equation*}
	which implies \eqref{main-many}. 
	
\end{proof}

\vspace{7pt}
\subsection{Completion of the proof}

\begin{proof}[Proof of Lemma~\ref{inputs}]
	It remains to prove \eqref{main-ann} and \eqref{free-test}.
	We take the fixed $\delta$ smaller than $1-\varepsilon$.
	For $H\gtrsim L=N^{1-\varepsilon}$, we have $\omega_N(H)=1$ and
	$\log(2+N+H)\lesssim\log(2+H)$. By \eqref{space},
	\eqref{annular-forcing-error} and \eqref{weighted-error-tail},
	the squared mass $b_{u_H}^2$ and the forcing error of $u_H$ are both
	$O(\Lambda_N(H)^{-2})$. Thus \eqref{fourth} gives
	\begin{equation*}
		\|u_H\|_{L^4(J\times\R^2)}
		\lesssim \frac{\log^{1/2}(2+H)}{\Lambda_N(H)},
	\end{equation*}
	which implies the $L^4$ bound in \eqref{main-ann}.
	
	For the bounds involving $Y_{\kappa,L}$, take
	$h=\Lambda_N(H)u_H$ or $h=S(t)f$, with
	$\|f\|_{L^2(\R^2)}=1$ and Fourier support as in
	\eqref{free-test}. In both cases, the mass and forcing error of $h$ satisfy
	\begin{equation*}
		\|h\|_{L^\infty(J;L^2(\R^2))}^2
		+\sup_{d\in\R^2}\int_J\int_{\R^2}
		|h(t,x+d)|\,|(\ii\partial_t+\Delta)h(t,x)|
		\dd x\dd t
		\lesssim1 .
	\end{equation*}
	We will prove $Y_{\kappa,L}(h;J)\lesssim
	H^{-1/2}\log^2(2+H)$ for both choices.
	
	To estimate this norm, decompose
	$P_Lu=\sum_{D\le4L}P_Lu_D$ and apply the triangle inequality
	in $L^{2\kappa}(|h(t,x)|^2\dd x\dd t)$.
	Integrating the kernel of $P_L$ and taking the supremum
	over translations gives
	\begin{equation}\label{weighted-annular-expansion}
		Y_{\kappa,L}(h;J)^{1/\kappa}
		\lesssim
		\sum_{D\le4L}
		\left(
		\sup_{d\in\R^2}
		\|h(t,x+d)u_D(t,x)^\kappa\|_{L^2(J\times\R^2)}
		\right)^{1/\kappa}.
	\end{equation}
	All sums are dyadic, with $u_1=P_1u$. Since $4L<N$ for
	sufficiently large $N$, \eqref{space} gives
	$\|u_D\|_{L^\infty(J\times\R^2)}\lesssim1$ throughout this sum.
	
	For $D\le c_\kappa N^\delta$, take $A=N^\delta$.
	The separation required in \eqref{radialbound} holds because
	$H\gtrsim N^{1-\varepsilon}$ and $\delta<1-\varepsilon$.
	Moreover, \eqref{low-energy-forcing-error} and
	\eqref{weighted-error-tail} give
	\begin{equation*}
		\|P_{c_\kappa A}\sigma_A\|_{L^1(J\times\R^2)}
		\lesssim N^{-\delta/3}\log^{2\kappa}(2+N)\lesssim1 .
	\end{equation*}
	Hence \eqref{radialbound} gives
	$C_*\lesssim H^{-1}\log(2+H)$ for $1\le K\le c_\kappa A$.
	Apply \eqref{recovergrp} for $D=1$, and \eqref{recoverann}
	with $K=D$ for $D\ge2$, putting the remaining $\kappa-1$
	factors in $L^\infty(J\times\R^2)$. We obtain
	\begin{equation*}
		\sup_d\|h(t,x+d)u_D(t,x)^\kappa\|_{L^2(J\times\R^2)}
		\lesssim (HD)^{-1/2}\log^{1/2}(2+H),
		\qquad 1\le D\le c_\kappa A .
	\end{equation*}
	
	For $c_\kappa A<D\le4L$, we have
	$\omega_N(D)\gtrsim1$ and $\Lambda_N(D)=D$.
	By \eqref{space}, \eqref{annular-forcing-error}, and
	\eqref{weighted-error-tail}, the squared mass and forcing
	error of $u_D$ are both $O(D^{-2})$.
	If $D\le H/16$, \eqref{mass-pair-bound} therefore gives
	\begin{equation*}
		\sup_d\|h(t,x+d)u_D(t,x)^\kappa\|_{L^2(J\times\R^2)}
		\lesssim
		\|u_D\|_{L^\infty(J\times\R^2)}^{\kappa-1}
		\sup_d\|h(t,x+d)u_D(t,x)\|_{L^2(J\times\R^2)}
		\lesssim (HD)^{-1/2}.
	\end{equation*}
	If $D>H/16$, then $D\sim H$ because $D\le4L\lesssim H$,
	so only a bounded number of dyadic radii occur.
	Applying \eqref{fourth} to $h$ and $u_D$ gives
	\begin{equation*}
		\sup_d\|h(t,x+d)u_D(t,x)^\kappa\|_{L^2(J\times\R^2)}
		\le
		\|h\|_{L^4(J\times\R^2)}
		\|u_D\|_{L^4(J\times\R^2)}
		\|u_D\|_{L^\infty(J\times\R^2)}^{\kappa-1}
		\lesssim H^{-1}\log(2+H).
	\end{equation*}
	Inserting these bounds into \eqref{weighted-annular-expansion} yields
	\begin{equation*}
		Y_{\kappa,L}(h;J)
		\lesssim_\kappa
		H^{-1/2}\log^{1/2}(2+H)+H^{-1}\log(2+H)
		\lesssim_\kappa H^{-1/2}\log^2(2+H).
	\end{equation*}
	This completes the proof of \eqref{main-ann} and
	\eqref{free-test}.
	
\end{proof}

\clearpage
\section*{Acknowledgement}
The author thanks Prof. Alex Cohen for providing financial support to cover the costs of ChatGPT usage during the preparation of this work.

\section*{Conflict of interest statement}
The author does not have any possible conflict of interest.

\section*{Data availability statement}
The manuscript has no associated data.

\bibliographystyle{plain}

\bibliography{planar_power_nls}
\noindent
{\small
	Courant Institute of Mathematical Sciences,
	New York University, New York, NY 10012, USA\par
	\noindent
	\textit{Email:} \texttt{jw9409@nyu.edu}\par
}

\end{document}